\documentclass[11pt, reqno]{amsart}
\usepackage{graphicx} 
\usepackage{amstext}
\usepackage{amsmath}
\usepackage{textcomp}
\usepackage{mathtools}
\usepackage[mathscr]{euscript}
\usepackage[english]{babel}
\usepackage{longtable}
\usepackage{float}
\usepackage{dutchcal}
\usepackage{array}
\usepackage{csquotes}
\usepackage{varioref}%place taple at exact place
\usepackage{appendix}
\mathtoolsset{showonlyrefs}
\usepackage[pdfencoding=auto, %hidelinks
colorlinks=true, linkcolor=blue, citecolor=green, urlcolor=blue ]{hyperref}

\usepackage{tabularx}
\usepackage{booktabs}
\usepackage{array}
\usepackage{xparse}    % For advanced command definition
\usepackage{bm}
\usepackage{txfonts}
\usepackage[dvipsnames, table]{xcolor}
\usepackage{xcolor}

\newcommand{\N}{\mathbb{N}}
\newcommand{\Z}{\mathbb{Z}}

\renewcommand{\c}{\mathbb{C}}
\newcommand{\M}{\mathbb{M}}

\def\sumn{\sum \nolimits}
\def\SL{{\rm SL}}

\def\a{\mathfrak a}
\def\b{\mathfrak b}

\usepackage{enumerate}
\usepackage{graphicx}
\usepackage{xcolor}
\usepackage{upgreek}
\usepackage{amsmath,amsfonts,amssymb,amsthm}
\usepackage{graphicx} % Required for inserting images
\usepackage[left=1.5cm, right=2cm, top=2cm, bottom=2cm]{geometry}

\newtheorem{thm}{Theorem}[section]
\newtheorem{lem}{Lemma}
\theoremstyle{definition}
\newtheorem{remark}{Remark}
\newtheorem{corollary}{Corollary}

\newtheorem{proposition}{Proposition}
\newtheorem{definition}{Definition}
\newtheorem{example}{Example}
\usepackage[backend=biber,style=alphabetic,sorting=nyt, doi=false, url=false]{biblatex}

\usepackage{url}
\usepackage{hyperref}
\hypersetup{
    colorlinks=true,
    linktoc=all,
    linkcolor=blue,
    citecolor=green,
    urlcolor=blue
}

\def\Z{\mathbb{Z}}
\def\Q{\mathbb{Q}}
\def\R{\mathbb{R}}
\def\H{\mathbb{H}}
\def\N{\mathbb{N}}
\def\C{\mathbb{C}}

\def\SL{{\rm SL}}

\usepackage{hyperref}

\makeatletter
\newcommand{\tagtext}[2]{%
  \@bsphack
  \csname phantomsection\endcsname % Ensures compatibility with hyperref
  \def\@currentlabel{#1}{\label{#2}}% Assigns the text to the label
  \@esphack
}
\makeatother

\begin{document}
\begin{abstract}
 In this paper, we establish the modularity properties of the generating series of automorphic objects (with integral weights) in the following two situations:

 (i) A suitably weighted generating series of the shifted convolution of an elliptic cusp form with a nearly holomorphic form (at special values) under mild conditions -- this is a weakly holomorphic modular form of integral weight.
 
 (ii) Certain generating series of traces of cycle integrals of nearly holomorphic modular forms -- this is a holomorphic modular form of half integral weight.  

 In both cases, we employ the method of holomorphic projection. We work out several special cases and examples where e.g. one gets explicit (or asymptotic) values of the automorphic objects under consideration. The holomorphic nature of the generating series plays an important role here.
\end{abstract}

\title{Shifted convolutions, cycle integrals and nearly holomorphic modular forms}
\author{Soumya Das and Vaibhav Kalia }
\date{}
\address [Soumya Das]{Department of Mathematics, Indian Institute of Science,
Bangalore, 560012, Karnataka, India.
}
\email{soumya@iisc.ac.in}
\address [Vaibhav Kalia]{Department of Mathematics, Indian Institute of Science,
Bangalore, 560012, Karnataka, India.
}
\email{itsvaibhavkalia@gmail.com, vaibhavk@iisc.ac.in}
\maketitle

\section{Introduction}

A recurring theme in the theory of modular forms is the remarkable phenomenon that generating series of interesting arithmetic and geometric invariants exhibit modularity. Classical instances of this phenomenon include theta series associated with positive definite quadratic forms, Eisenstein series encoding divisor sums, and the generating series of Hurwitz class numbers, which admits a non-holomorphic modular completion of weight $3/2$ by a celebrated result of Zagier \cite{Zagier1975}. Other striking examples are furnished by the generating series of traces of singular moduli, studied by Zagier (cf. \cite{Zagier2002}), and of cycle integrals of cusp forms along closed geodesics on modular curves, arising in the work of Shintani \cite{Shintani1975}. In a substantially more general geometric setting, the work of Kudla and Millson (see \cite{Kudla2004}) relates periods and intersection numbers of special cycles on locally symmetric spaces to Fourier coefficients of Siegel modular forms. The Kudla program further extends this philosophy to generating series with coefficients in Chow groups and arithmetic Chow groups of Shimura varieties, linking their modularity to special values and derivatives of automorphic $L$-functions. A common feature underlying these developments is that modularity endows seemingly disparate arithmetic and geometric quantities with a rich analytic and algebraic structure, often revealing relations that are not apparent from their original definitions. There are lots of connections to CFT, String theory in Physics, which we do not discuss here.

The present paper can be thought of as an addition to the literature in the above mentioned framework. It has inspiration from the recent works of Mertens-Ono \cite{mertens2016special} and Li-Zemel \cite{Li-Zemel}. These are described in the Subsections~\ref{Mono-intro} and ~\ref{cycle-intro} respectively.

\subsection{Generating functions related to shifted-convolution data} \label{Mono-intro}

The work \cite{mertens2016special} considers the modularity of special value of the shifted convolution series attached to two modular forms $g_1,g_2$, defined as
\begin{equation}
D(g_1,g_2,N;s)
:=
\sumn_{n\geq 1}b_1(n+N)\overline{b_2(n)}\,n^{-s}.
\end{equation}
This series was introduced by Selberg \cite{Selberg1965} and its meromorphic continuation was established by
Hoffstein and Hulse \cite{HoffsteinHulse2016}. These are important objects of study; and e.g. have a lot of applications to subconvexity and moments of $L$-functions.
In applications one often needs to sum over the ``shift'' $N$. In relation to the theme of modularity, 
 Mertens and Ono \cite{mertens2016special} 
studied the generating series of ``symmetrized shifted convolution series"  \( \displaystyle \widehat{D}(N)=\widehat{D}(g_1,g_2;N,k-1):=D(g_2,g_1,-N;k-1)-D(\bar{g}_1,\bar{g}_2,N;k-1)\); i.e. the function defined by $\sumn_{N \ge 1} \widehat{D}(N)q^N$ ($q=e(z)=\exp(2 \pi i z)$), and proved that it is modular up to a correction term. In modern terminology, we may say that it has a certain mock-modular behaviour.
Following this discovery, several related works are now available, e.g., Beckwith \cite{Beckwith2017}, Ali–Mani 
\cite{AliMani2018} -- these further study the arithmetic and analytic properties of such series.

One of the first objectives of this paper is to generalize, and investigate the corresponding  properties of (special values of) the shifted convolution series attached to nearly holomorphic modular forms.
Nearly holomorphic modular forms provide a natural setting for studying
differential operations on modular forms while retaining modularity. We say that a real analytic modular form $f:\mathbb{H}\to\mathbb{C}$ is a nearly holomorphic forms of depth $p$ if
\begin{align}\label{gen-f-exp-nearrly}
f(\tau)= \sumn_{\ell=0}^{p}\frac{\mathrm{f}_{\ell}(\tau)}{v^\ell}=\sumn_{n\gg -\infty}\sumn_{\ell=0}^{p}\frac{a_\ell(n)}{y^\ell}q^{n},   
\end{align}
for some $p\in \mathbb{N}\cup\{0\}$, holomorphic functions $\mathrm{f}_{j}:\mathbb{H}\to\mathbb{C}$ and $f_p \neq 0$. Moreover  similar expansion should hold at all cusps. Here $p$ is called the depth of $f$. For $r\in \N$, let $ {M}_{k}^{!,\leq p}(r)$\footnote{The superscript $!$ in the notation indicate that we may have exponential growth at the cusps of $\Gamma_0(r)$.} denote the space of nearly holomorphic forms of depth at most $p$ for $\Gamma_0(r)$ (see Section \ref{prem-sec} for the definition). These forms are closely
tied to quasimodular forms, and they arise in the algebraicity
of special values of $L$-functions \cite{Shimura1987}. We denote $ {S}_{k}^{\leq p}(r)$ by the subspace of ${M}_{k}^{!,\leq p}(r)$ consisting of the forms that vanish and are bounded at the cusps of $\Gamma_0(r)$ respectively (see Section \ref{prem-sec} for the definition). For $p=0$, $ {S}_{k}^{\leq 0}(r):=S_{k}(r)$ is the space of elliptic cusp forms and ${M}_{k}^{!,\leq 0}(r):=M_{k}^{!}(r)$ is the space of weakly holomorphic forms, the  functions that are holomorphic on the upper half-plane and meromorphic at the cusps of $\Gamma_0(r)$.

Let $H_{k}(r)$ be the space of harmonic Maass forms of weight $k$ with respect to $\Gamma_0(r)$ (see Definition \ref{hmf-def} in Section \ref{prem-sec}). For a cusp form $\displaystyle g=\sumn_{m\geq 1}b(m)q^m\in S_{k_2}(r)$, let $M_g\in H_{2-k_2}(r)$ such that $\xi_{2-k_2}M_g=g$ \cite[Proposition 3.2 and Theorem 3.7]{BruinierFunke2004}, where $ \displaystyle \xi_k:=2iy^k\overline{{\partial_{\overline{\tau}}}}$ is the anti-linear differential operator. Here, $g$ is sometimes referred to as a {\it shadow} of $M_g$. Denote by $M_{g}^{+}(\tau)$ the holomorphic part of $M_g$ (see \eqref{F-exp-hmf}). Let $N\geq 1$ and a nearly holomorphic cusp form $f\in  {S}_{k_1}^{\leq p} (r)$ be as in \eqref{gen-f-exp-nearrly}. We denote $U_{j}(N)$ by the $N$-th Fourier coefficient of  $f_jM_{g}^{+}$ for {$0\leq j\leq p$ } defined in \eqref{hol-part-proj}. We define, and also make the following standing assumptions throughout the paper:
\begin{align} \label{K-def}
K:=k_1+2-k_2, \quad K>\max\{2,p+1\}  \quad \text{ or that } \quad K=2 \text{ and } p=1. 
\end{align}
For $m\geq 1$ and $s\in \C$, we define 
\begin{align}
 &W_{K,t}(N,m;s)=\frac{N^t(K-2-t)!}{(K-2)!}\left[\frac{1}{m^{s}}-\sumn_{\ell=0}^{K-2-t}\frac{(s)_\ell N^\ell}{\ell!(N+m)^{s+\ell}}\right], \quad { t\leq K-2 } \label{eq:Wj-neq2}\\
 &W_{2,1}(N,m;s)=-\frac{N}{m^{s}}\left[\log\left(1+\frac{m}{N}\right)-\sumn_{\ell=1}^{k_2-2}\frac{1}{\ell}\left(\frac{m}{N+m}\right)^{\ell}\right].\label{eq:Wj-eq2}
\end{align}
Note that $W_{2,0}(N,m;s)$ can be obtained from \eqref{eq:Wj-neq2}.
Using this data, we define the shifted convolution series 
\begin{align}\label{shifted-series}
D_K(f,g,N;s):=\sumn_{j=0}^{p}\sumn_{m=1}^{\infty}a_{j}(N+m)\bar{b}(m)W_{K,j}(N,m;s) .   
\end{align}
Analytic properties of this series are studied in Section \ref{shifted-proof0-sec} and it is holomorphic in the half-plane ${\rm Re}(s)>k_2-\frac{K}{2}-\delta$ for some $\delta>0$. The following result establishes the modular nature of generating series of $D_K(f,g,N,s)$ at $s=k_2-1$.
It will be interesting to investigate the modularity of $D_K(f,g,N,s)$ for $s \in \C$ after analytic continuation. The reader may also note that when the depth $p=0$, the above series in \eqref{shifted-series} reduces to the ``symmetrized'' shifted convolution series considered in \cite{mertens2016special}.

\begin{thm}\label{main-shifted-thm}
Fix integers $k_1 , k_2 \ge 2$. Let $f(z)\in  {S}_{k_1}^{\leq p}(r)$ having Fourier expansion as in \eqref{gen-f-exp-nearrly}. For $g=\sumn_{m=1}^{\infty}b(m)q^m\in S_{k_2}(r)$, let $M_g\in H_{2-k_2}(r)$ having its shadow $g$. Define for $N\in \Z$
\begin{align} \label{dk-def}
c(N):=\sumn_{j=0}^{\min \{p,K-2\}}    \frac{N^j(K-2-j)!}{(K-2)!}U_{j}(N)-\delta_{N\geq 1}\frac{(k_2-2)!}{(4\pi)^{k_2-1}}D_{K}(f,g,N;k_2-1).
\end{align}   Let $K$ be as in \eqref{K-def}. Then the generating series of $c(N)$, i.e. $\sumn_{N\gg-\infty}c(N)q^N\in\begin{cases} M_{K}^{!}(r), &{\rm if}\,K>\max\{2,p+1\},\\
S_{2}(r) &{\rm if}\,K=2,p=1,\\\end{cases}$
where we assume that $fM_g$ has exponential decay at the cusps of $\Gamma_{0}(r)$ in the case $K=2,p=1$.
\end{thm} 

\begin{remark}\label{thm1-rem}
\leavevmode
\begin{enumerate}
\item For $K=2,p=1$, exponential decay is assumed because rapid growth of \(fM_g\) at the cusps can make the standard  regularized holomorphic projection (see Proposition \ref{proj-prop}) inapplicable. In addition, the terms involving negative powers of \(y\) can cause the projection integrals to diverge, depending on the total weight and the asymptotic behaviour of the Fourier coefficients. 
  \item  
  If $f\in S_{k_1}(r)$ and $K=2$, our theorem recovers the
$\nu=0$ case of \cite[Theorem 1.1]{mertens2016special},
 assuming additionally that $fM_g$ {decays exponentially}. Although the referenced theorem addresses the more general
Rankin--Cohen brackets without requiring such decay, 
our result applies to the products $fM_g$ of arbitrary weight
$K\geq 2$, and permits $f$ to be nearly holomorphic, of
depth at most $1$ when $K=2$ for simplicity. Depth $p>1$ can also be handled. 

\item 
It is easy to see that the decay condition in our Theorem is not void. As an example on ${\rm SL}_{2}(\Z)$, set $f=\Delta^2$ and let $g\in S_{24}(1)$ be the Poincar\'e series with seed $q$, where $\Delta$ denotes Ramanujan’s delta function. The pre-image $M_g$ of $g$ was constructed in \cite[Theorem 8.4]{Ono2009} which satisfies $M_{g}(\tau)=\beta q^{-1}+O(1)$ for some $\beta\neq 0$. This gives the required decay. 
  \item Whenever $S_{K}(r)=\{0\}$ (e.g. when $k_1+2<k_2$), the above theorem gives an explicit evaluation of the shifted convolution series in question, in terms of finite sum convolutions of the Fourier coefficients of $f$ and $M_g^+$.
\end{enumerate}
\end{remark}
As noted in Remark~\ref{thm1-rem}~(1), setting $f\in S_{k_1}(r)$ and $K=2$ gives the shifted convolution series in \cite{mertens2016special}. One wonders what happens when $k_1=k_2=1$.  
Naively going by the formula given in \eqref{dk-def} for the quantities $D_{K}(f,g,N;k_2-1)$ at $k_2=1$ gives nothing. First of all, that we can evaluate it at $k_2-1=0$ is already a bit subtle but its possible.
In fact, $D_{K}(f,g,N;s)$ is well defined in a half-plane containing $0$, which can be seen using the Abel summation and the power saving estimate of Harcos \cite{har03}. Then equation \eqref{eq:Wj-neq2} and ~\eqref{shifted-series} shows that $D_2(f,g,N,0)=0$.
 Interestingly though, the series $D_2^{\prime}(f,g,N,0)$ still has a modular interpretation. We prove this in the theorem below. It is for elliptic modular forms of weight $1$, and  seems to be new. Let $\chi_r$ be a Dirichlet character modulo $r$. Write $S_1(r,\chi_r)$ for the space of weight-$1$ cusp forms of level $r$ with character $\chi_r$, and $H_1(r,\bar{\chi}_r)$ for the space of weight-$1$ harmonic Maass forms of level $r$ with character $\bar{\chi}_r$.
\begin{thm}\label{wt-1-main-thm}
 Let $f,g\in S_1(r,\chi_r)$. Moreover, let $M_g\in H_1(r,\bar{\chi}_r)$ has its shadow $g$.  Then 
\begin{align}
\sumn_{N\geq 1} D_2^{\prime}(f,g,N,0)q^N =fM_g^++F ,  
\end{align}
where $F\in M_2^{!,\mathcal Q}(r):=\C E_2\oplus M_2^{!}(r)$.
 \end{thm}
It follows from \eqref{eq:Wj-neq2} and ~\eqref{shifted-series} that $\lim_{s\to 0}\Gamma(s)D_2(f,g,N,s)=D_2^{\prime}(f,g,N,0)=\sum_{m=1}^{\infty}a(N+m)\bar{b}(m)\log\big(\frac{m+N}{m}\big)$, where $f(\tau)=\sum_{m= 1}^{\infty}a(m)q^m$ and $g(\tau)=\sum_{m= 1}^{\infty}b(m)q^m$. 
In some special cases, we can say more about these derivatives. 
Let $p>3$ be a prime that satisfies $p\equiv3\pmod{4}$, and set $F=\Q(\sqrt{-p})$. Write $\mathscr{H}$ for the Hilbert class field of $F$ and $\mathcal{O}_\mathscr{H}$ for its ring of integers. For each nontrivial character $\psi$ of the class group ${\rm CL}(F)$, put
\[
r_{\psi}(n):=\sumn_{\substack{\mathfrak{a}\subseteq\mathcal{O}_F\\N(\mathfrak{a})=n}}\psi([\mathfrak{a}]).
\]
The associated theta series $\theta_{\psi}(\tau):=\sum_{n=1}^{\infty}r_{\psi}(n)q^n$ belongs to $S_{1}(p,\chi_p)$, where $\chi_p$ is the Legendre symbol. Let $W_p=\begin{psmallmatrix}
    0&-1\\p&0
\end{psmallmatrix}$ be the Fricke involution that acts on $g:\H\to\C$ by $g|_{1}W_p(\tau)=\frac{1}{\sqrt{p}\tau}g(-\frac{1}{p\tau})$. Building on these assumptions, we have the following.
 
\begin{corollary}\label{d-li-corollary}
 Let $\theta_\psi, \theta_\phi\in S_{1}(p,\chi_p)$ be distinct eigenform as above, and keep the above setting. If $p$ is further chosen so that $S^{+}_{2}(p):=\{f\in S_2(p):f|_2W_p=f\}=\{0\}$, then for all $N\geq 1$ we have
\[
D_2^{\prime}(\theta_\psi, \theta_\phi,N,0)=
\sumn_{m=1}^{\infty}r_{\psi}(N+m)\overline{r_\phi}(m)\log\!\left(\frac{m+N}{m}\right)
\in V:={\rm span}_{\overline{\Q}}\{\log|\alpha|:\alpha\in \mathcal{O}^{\times}_\mathscr{H}\}.
\]
\end{corollary}
Thus the weighted shifted convolution series of ideal counting coefficients $r_{\psi}(n)$ and $r_{\phi}(n)$ 
\iffalse is given explicitly in terms of a finite convolution of $r_{\psi}(n)$'s  and mock-modular coefficients $r_{\phi}^+(t)$ which
\fi 
can be expressed in terms of logarithms of algebraic numbers in $\mathscr{H}$. This will follow from our Theorem~\ref{wt-1-main-thm} along with results from \cite[Theorem 1.1 (ii)]{Duke-Li} (See Section \ref{d-li-co-pf-sec} for the proof). This seems to be quite unexpected. {We remark here that the set $\mathcal{P}$ of primes such that $S^{+}_{2}(p)=\{0\}$ are precisely the ones for which the genus of the curve $X_0^+(p) = \overline{\langle \Gamma_0(p), W_p \rangle \backslash \H}$ is zero, and that these are also precisely the set consisting of the $15$ prime divisors of the Monster group; see \cite[Corollaire, p.~7-07]{Ogg1975}. We also have the condition $p \equiv 3 \mod 4$.}

{\begin{example} \label{example-s32}
This example illustrates the case where the dimension of the space of cusp form is not necessarily zero, and one can say much more about the quantity $D_K(\cdots)$. For instance, with $K=2$,
take $h=\eta^2(4\tau)\eta^2(8\tau)=\sumn_{m\geq 1}c_{32}(n)q^n\in S_{2}(32)$, the unique newform with CM by $\Q(i)$ cf. \cite{Ono2004WebModularity}. Let $R_k$ be the Maass weight raising operator defined in \eqref{raising-def} with ${\bf{D}}:=q\frac{d}{dq}$. Consider $f=R_{4}h^2$ and $g\in S_6(32)$ be the Poincare series constructed by the seed $q$. 
Since $\dim S_2(32)=1$ and  $h=q+O(q^2)$, consequently, the quantity $c(N)$ given by \eqref{dk-def} satisfies $\displaystyle c(N)=c(1)c_{32}(N)$. 
A computation in Example 1 in the Appendix~\ref{appendix1} shows that $c(1)>0$, and this gives $c(N)\neq 0$ if and only if $c_{32}(N)\neq 0$. However, using \cite[Theorem 3]{MartinOno}, for $p\nmid 32$ we have 
\begin{align}\label{c-32-form}
c_{32}(p) = \begin{cases} 
0 & \text{if } p \equiv 3 \pmod{4}, \\
(-1)^{n+m}(4n+2) & \text{if } p \equiv 1 \pmod{4}, \ p = (2n+1)^2 + 4m^2, \ n,m \geq 0,
\end{cases}
\end{align}
and observe from the definition of $h$ that $c_{32}(N)=0$ whenever $2\mid N$. As the coefficients of $h$ are multiplicative, for any $N$ away from $2$, we have 
$\displaystyle  c_{32}(N)=\prod c_{32}(p^{e_p})$. \   
Next, note that when $p\equiv 3\pmod 4$, using Hecke recurrence at $p^r$ and  \eqref{c-32-form}, we get
$ \displaystyle c_{32}(p^{2r})\neq0,\quad c_{32}(p^{2r+1})= 0.$   

When $p\equiv 1\pmod4$, using \eqref{c-32-form}, we get $p\nmid c_{32}(p) $, as the divisibility would imply $p\mid 2n+1$. As $2n+1<\sqrt{p}<p$, this in not possible.  Hecke relation and induction then shows that
$ \displaystyle c_{32}(p^r)\equiv c_{32}(p)^r\pmod p$, \
and thus $c_{32}(p^r)\neq 0$. It follows that $c_{32}(N)\neq 0 $ if and only if no odd power of $p$ occurs in $N$ when $p\equiv 3 \pmod 4$. Thus $c(N)\neq 0$ if and only if $N$ is odd sum of two squares.
\end{example}
}

\subsection{Background on the traces of cycle integrals of modular forms} \label{cycle-background}

Recall that when $p=0$, $ {M}_{k}^{!,\leq 0}(1)$ is the space of the weakly holomorphic modular forms. In weight zero, {the distinguished example is the classical $j$-function.} The values of the classical $j$-function
at CM points are known as \emph{singular moduli}; they are algebraic
integers and are fundamental in explicit class field theory for
imaginary quadratic fields. In his foundational work, Zagier~\cite{Zagier2002}
investigated generating series of traces of singular moduli. 

A real quadratic analogue of singular moduli is obtained by replacing
CM values with integrals along closed geodesics associated with
indefinite binary quadratic forms.  Such cycle integrals already play
a central role in Shintani's work \cite{Shintani1975}, which showed that suitable generating
series of cycle integrals of holomorphic cusp forms are cusp forms
of half-integral weight. To underpin our discussion, we first discuss binary quadratic forms and associated geodesics. A nonzero integer $d$ is called a discriminant if $d\equiv 0,1\pmod{4}$,
and it is called \emph{fundamental} if it is the discriminant of a
quadratic field. For a discriminant $d$, let $\mathscr{Q}_d$
denote the set of integral binary quadratic forms of discriminant $d$. The group $\bar{\Gamma}:=\mathrm{PSL}_2(\mathbb{Z})$ acts on
$\mathscr{Q}_d$ by linear changes of variables and results in finitely many classes $\bar{\Gamma}\setminus \mathscr{Q}_d$. Let $d>0$ be a discriminant. Each $Q=[a,b,c]\in \mathscr{Q}_d$ gives rise to a geodesic 
\begin{align}
\mathcal{S}_{Q}:=\{z\in \H: a|z|^2+b  \Re(z)+c=0\}.    
\end{align}
in the upper half-plane $\mathbb{H}$. In the case when $d$ is not a perfect square, the stabilizer group of $\bar{\Gamma}_Q$ of $Q$ is infinite cyclic and $\mathcal{C}_Q$ forms a closed geodesic on the modular curve $\bar{\Gamma}\setminus\mathbb{H}$. Let $\Delta$ be a fundamental discriminant and $d$ be discriminants satisfying $(-1)^{k}d, (-1)^{k}\Delta>0$. Let $f$ be a smooth function of weight $2k$ for $\Gamma_{0}(1)$. Define for $\sqrt{\Delta d}\not \in \mathbb{Z}$
\begin{align}\label{def:twisted-trace-gen}
 {\rm Tr}_{\Delta,d}(f)   :=\sumn_{Q\in \bar{\Gamma}\setminus \mathscr{Q}_{\Delta d}}\chi_{\Delta}(Q)\int_{ \mathcal{C}_Q }f(z)Q(z,1)^{k-1}dz,
\end{align}
where \(\chi_D:\mathscr{Q}_{dD}\to\{\pm1\}\) is generalized genus character defined by 
\[
\chi_{D}(Q)=\begin{cases}\label{genus-char-def}
\left(\frac{D}{n}\right)\ &\text{ if } \gcd(a,b,c,D)=1,\ [a,b,c]\text{ represents }n,\ \gcd(D,n)=1,\\
0\ &\text{ otherwise}.
\end{cases}
\]
We refer to the exposition given by Gross, Kohnen, and Zagier in \cite[p. 508]{GKZ1987} for  more about these characters. When $\Delta d$ is a perfect square, more care is required. In this case, $\bar{\Gamma}_Q$ is trivial, and $\mathcal{C}_Q$ forms an infinite geodesic joining cusps of $\bar{\Gamma}$. For an  $f$ as above, which may have exponential growth towards cusps, the cycle integrals $ \displaystyle \int_{\mathcal{C}_Q}f(z)Q(z,1)^{k-1}dz$ may diverge and we need to define the regularized version of these traces. The theta lift constructed by Li and Zemel \cite{Li-Zemel} address this issue as well. For each $j$ with $0\le j\le r$, let $g_j=\gcd(j,r)$, and define $a_j=j/g_j$ and $q_j=r/g_j$. Take $\rho_0=0$; for $j>0$, set $\rho_j=u_j/q_j$, where $u_j$ is the unique integer satisfying $0\le u_j<q_j$ and $a_j u_j\equiv 1\pmod{q_j}$. Following  \cite{Li-Zemel}, define for $\Delta d=r^2>0$,
\begin{align}\label{square-trace-non-twist}
\operatorname{Tr}_{\Delta,d}(f)
:= {}&  \lim_{T\to\infty}\Big(
\sumn_{j=0}^{r-1}
\chi_{\Delta}(Q_j)\int_{\frac{(j,r)^2}{r^2}T^{-1}}^{T}
f\!\left(-\frac{j}{r}+iy\right)
(riy)^{k-1} i\,dy\\
&+ i^kr^{k-1} 
\sumn_{\substack{0\le l\le p\\ n\in \Z}}
a_l(n)\sumn_{j=0}^{r-1}\chi_{\Delta}(Q_j)\left[e\left(-\frac{nj}{r}\right)+(-1)^ke(n\rho_j)\right]\phi_n(k-l,T;2\pi)\Big),
\end{align}
where $\phi_n$ is defined in \eqref{phi-n-reg} and $Q_{j}:=[0,r,j]$ are classes of $\bar{\Gamma}\setminus \mathscr{Q}_{\Delta d}$.

\subsection{Generating functions of traces of cycle integrals} \label{cycle-intro}

In the setting of modular functions,
Duke, \.{I}mamo\u{g}lu, and T\'oth~\cite{DIT11} established a fundamental
connection between cycle integrals of the $j$-function and mock
modular forms of weight $1/2$. These results motivated further study of the modularity of generating
series associated with CM traces and cycle integrals, see e.g. 
\cite{ANS2018,ANSShintani,BGK2014,BFI,DengMatsusakaOno2024}, among many others.
These results reveal a close relationship between CM traces, geodesic
periods, and modular generating series. More recently, Li and Zemel \cite{Li-Zemel} investigated the Shintani theta lift for nearly holomorphic forms. We briefly describe their result below.

Let $\displaystyle \mathbf{L} := -2iy^2 \partial_{\bar{\tau}}$ denote the Maass weight-lowering operator that maps a form of weight $k$ to a form of weight $k-2$ for $\Gamma_0(1)$.  For $f\in  {M}_{2k}^{!,\leq p}(1)$, \cite{Li-Zemel} shows that the traces ${\rm Tr}_{\Delta,d}({\bf L}_{\tau}^{2j}f)$ for $0\leq j\leq \lfloor\frac{p}{2}\rfloor$ appear as the Fourier coefficients of a nearly holomorphic modular form. Their result is, in fact, more general: they constructed real analytic modular forms that encode cycle integrals and CM traces of nearly holomorphic forms. As the statement requires substantial notation, we do not reproduce it here and instead refer the reader to \cite[Theorem 1.2]{Li-Zemel} for the full result. Using their result, for $f\in  {M}_{2k}^{!,\leq p}(1)$, we also study the generating series of weighted traces $ \displaystyle \{{\rm Tr}_{\Delta,d}({\bf L}_{\tau}^{2j}f)\}_{j=0}^{\lfloor\frac{p}{2}\rfloor}$ in $d$ aspect and establish its modularity (see Theorem \ref{main-thm1}).

For $f\in  {M}_{2k}^{!,\leq p}(1)$, we define the linear combination of traces of ${\bf L}$-images of $f$ by
\begin{align}\label{main-traces-comb}
\mathcal{T}_{\Delta,d}(f) :=  \sumn_{j=0}^{\lfloor\frac{p}{2}\rfloor}|\Delta|^j\alpha_d(j,k){\rm Tr}_{\Delta,d}({\bf L}_{\tau}^{2j}f),
\end{align}
where the coefficients are given by
\begin{align}\label{const-mainth1}
\alpha_d(j,k):=\frac{d^{j}\Gamma(k-j-\frac{1}{2})}{4^{j}j!}\cdot
\end{align}
For notational convenience, we set the notation 
\begin{align}
\operatorname{Tr}_{1,d}(f):=\operatorname{Tr}_{d}(f) \text{ and } \mathcal{T}_{1,d}(f):=\mathcal{T}_{d}(f)  .
\end{align}
For $k\in \frac{1}{2}+\mathbb{Z}$, we let $\M_{k}^+(4)$ (resp. $\mathbb{S}_k^{+}(4)$) denote the space of modular forms (resp. cusp forms) of weight $k$ for $\Gamma_{0}(4)$ satisfying Kohnen's plus space condition. Furthermore,  let $[.\,,.]_\nu$ denote the $\nu$-th Rankin-Cohen bracket, a bilinear differential operator recalled in Section \eqref{section-rc-brakcet}. By Corollary \ref{bracket-nearly}, if $f_1(\tau)\in  {M}_{k_1}^{!,\leq p_1}(1)$ and $f_{2}(\tau)\in  {M}_{k_2}^{!,\leq p_2}(1)$, then $[f,g]_{\nu}$  is a nearly holomorphic holomorphic modular form of depth $p_1+p_2+\nu$, and we write (cf. the convention for the Fourier expansion as in \eqref{gen-f-exp-nearrly} -- we omit the dependence on $\nu$ for simplicity of notation)
\begin{align}
[f_1,f_2]_{\nu}(\tau)=\sumn_{n\gg -\infty}\sumn_{j=0}^{p_1+p_2+\nu}\frac{a_j(n)}{y^j}q^{n}.\label{bracket-nearly-intro-exp}
\end{align}
Let $L(s,\chi_\Delta):=\sumn_{m=1}^{\infty}\left(\frac{\Delta}{n}\right)n^{-s}$ defined for ${\rm Re}(s)>1$ that extends analytically to the whole complex plane. Our next main theorem establishes modularity for the generating series of  traces of cycle integrals involving Rankin-Cohen brackets of nearly holomorphic modular forms.  
\begin{thm}\label{main-thm1}
    Let $f_1\in {M}_{2k_1}^{!,\leq p_1}(1)$ and $f_2\in {M}_{2k_2}^{!,\leq p_2}(1)$  with $k:=k_1+k_2+\nu>0$. Moreover, assume $p_1+p_2+\nu<k$.
    \begin{enumerate}
        \item If $k$ is even, we have 
        \begin{align}
-a_0(0)\frac{B_{k_1+k_2+\nu}}{k_1+k_2+\nu}\Gamma\big(k_1+k_2+\nu-\frac{1}{2}\big)+\sumn_{t\geq1}\mathcal{T}_{t}([f_1,f_2]_{\nu})q^{t}\in \mathbb{M}_{k+\frac{1}{2}}^+(4),
\end{align}
where $B_k$ is the $k$-th Bernoulli number and $a_{0}(0)$ is defined \eqref{bracket-nearly-intro-exp}.
\item If $k>1$ is odd,  for each discriminant $\Delta<0$, we have 
\begin{align}
 &a_{0}(0)L(1-k,\chi_\Delta)+\frac{1}{\Gamma(k-\frac{1}{2})}\sumn_{t\geq1}\mathcal{T}_{\Delta,-t}([f_1,f_2]_{\nu})q^t\in \mathbb{M}_{k+\frac{1}{2}}^+(4),
\end{align}
where $a_{0}(0)$ is defined \eqref{bracket-nearly-intro-exp}.
    \end{enumerate}
    If $a_0(0)=0$, the respective forms lie in $\mathbb{S}_{k+\frac{1}{2}}^+(4)$.
\end{thm}
\begin{remark}
We note that when $p_1+p_2+\nu\in \{0,1\}$, Theorem \ref{main-thm1} (1) follows from \cite[Theorem 1.2]{Li-Zemel}    
\end{remark}

It is well known that holomorphic cusp forms of {\it small} weights and levels encode various interesting arithmetic functions as generating series -- e.g. via relationship to partitions, class numbers, representation numbers of quadratic forms etc. The fact that our generating functions land in the spaces of holomorphic modular forms, thus gives us the advantage to compute the traces in terms of such known special arithmetic functions. As far as we are aware of, explicit arithmetic evaluations of traces of cycle integrals have received comparatively less attention. We give some examples (see, for instance \cite{ANSShintani,KohnenZagier1984}, among others).  

Let $\sigma_{k}(n)$ be defined as the sum of the $k$-th powers of the positive divisors of $n$. Let \(\mathcal{H}_{k+\frac{1}{2}}(\tau)\) denote Cohen’s Eisenstein series \cite{Cohen}, which has a Fourier expansion of the shape
\begin{align}\label{f-exp-cohen}
 \mathcal{H}_{k+\frac{1}{2}}(\tau)=\sumn_{\substack{n\geq0\\n\equiv 0,3 \pmod{4}}}  h_{k+\frac{1}{2}}(n)q^n\in \mathbb{M}_{k+\frac{1}{2}}^+(4). 
\end{align}
Its \(n\)-th Fourier coefficient is given by
\begin{align}\label{n-th-coeff-cohen}
h_{k+\frac{1}{2}}(n)=\frac{L(1-k,\chi_\delta)}{\zeta(1-2k)}\sumn_{d\mid f}\mu(d)\left(\frac{\delta}{d}\right)d^{k-1}\sigma_{k-1}\left(\frac{f}{d}\right),
\end{align}
in the situation where \(-n=\delta f^2\) and \(\delta\) is the fundamental discriminant associated to the extension \(\mathbb{Q}(\sqrt{-n})/\mathbb{Q}\). We also set $h_{k+1/2}(0)=1$.

\begin{example}\label{trace-formula-corollary}
Let $f\in  {M}_{2k}^{!,\leq p}(1)$ with $k\in \{2,3,4,5,7\}$. Moreover, assume that $p<k$ and $\Delta<0$ be a fundamental discriminant. We have   
\begin{enumerate}
    \item  For $k\in\{2,4\}$, $\sumn_{j=0}^{\lfloor\frac{p}{2}\rfloor}\alpha_t(j,k){\rm Tr}_{t}({\bf L}_{}^{2j}f)=0$ for all positive $t\equiv 0,1\pmod{4} $. 
    \item  For $k\in \{3,5,7\}$ and $a_{0}(0)=0$, $\sumn_{j=0}^{\lfloor\frac{p}{2}\rfloor}\alpha_t(j,k)|\Delta|^j{{\rm Tr}_{\Delta,t}({\bf L}_{}^{2j}f)}=0$ for all positive $t\equiv 0,3\pmod{4} $.
    \item  For $k\in \{3,5,7\}$ and $a_{0}(0)\neq0$, 
    \begin{align}
     \sumn_{j=0}^{\lfloor\frac{p}{2}\rfloor}\alpha_t(j,k)|\Delta|^j{{\rm Tr}_{\Delta,t}({\bf L}_{}^{2j}f)}   = \mathfrak{m}_{f,k}(\Delta,\delta)\sumn_{d\mid f}\mu(d)\left(\frac{\delta}{d}\right)d^{k-1}\sigma_{k-1}\left(\frac{f}{d}\right),
    \end{align}
    where we write \(-t=\delta f^2\) with \(\delta\) is the fundamental discriminant and denote 
    \begin{align}
   \mathfrak{m}_{f,k}(\Delta,\delta):= \Gamma\left(k-\frac{1}{2}\right)\,a_{0}(0)\frac{L(1-k,\chi_\Delta)L(1-k,\chi_\delta)}{\zeta(1-2k)}.
    \end{align}
\end{enumerate}
\end{example}
Using Theorem \ref{main-thm1} (1) and (2), and for the values of $k$ in the assumption of (1) and (2) of the above example, the generating series lie in $ \mathbb{S}_{k+\frac{1}{2}}^+(4)=\{0\}$. This establishes (1) and (2) of the example by comparing the coefficients. To establish (3), note that 
\begin{align}
a_{0}(0)L(1-k,\chi_\Delta)+\frac{1}{\Gamma(k-\frac{1}{2})}\sumn_{t\geq1}\mathcal{T}_{\Delta,t}(f)q^t- a_{0}(0)L(1-k,\chi_\Delta)\mathcal{H}_{k+\frac 12}(\tau)\in  \mathbb{S}_{k+\frac{1}{2}}^+(4)=\{0\}  .
\end{align}
On comparing the coefficients of the above proves (3) of Example \ref{trace-formula-corollary}.
\begin{example} \label{examplee2}
Let $E_{2}^*(\tau):=1-24\sumn_{n\geq1}\sigma_{1}(n)q^n-{3}/{\pi y}$ be the non-holomorphic Eisenstein series of weight 2 for $\Gamma_0(1)$. Now we give asymptotic formula for the traces of cycle integrals of the family $\{j_{m}'(E_{2}^*)^{2n}\}_{n\in \N}$ using our results, the Kohnen–Zagier formula together with the Weyl-type subconvexity bound due to Petrow and Young \cite{PetrowYoung2019}. Note that $j_{m}'(E_{2}^*)^{2n}\in  {M}_{2(2n+1)}^{!,\leq 2n}(1)$. Fix the notation $a_{0,2j}^{m}(0)$ for the constant term in the depth-zero part of $j_{m}'(E_{2}^*)^{2j}$.   Hence, by applying Theorem \ref{main-thm1} (2) with the choices \(f_{1}=j_{m}'(E_{2}^{*})^{2n}\), \(f_{2}=1\), and using \eqref{f-exp-cohen}, we obtain
\begin{align}
 a_{0,2n}^{m}(0)L(-2n,\chi_\Delta)+\frac{1}{\Gamma(\frac{1}{2}+2n)}\sumn_{t\geq1}\mathcal{T}_{\Delta,|t|}(j_{m}'(E_{2}^*)^{2n})q^t-a_{0,2n}^{m}(0)L(-2n,\chi_{-\Delta})\mathcal{H}_{2n+1+\frac{1}{2}}\in \mathbb{S}_{2n+1+\frac{1}{2}}^+(4)  .\label{def:cusps-sub} 
\end{align}
For notational convenience, we define
\begin{align}
&\mathcal{A}_{\ell,m}:=a_{0,2\ell}^{m}\frac{L(-2\ell,\chi_{\Delta})}{\zeta(-4\ell-1)},\quad\mathcal{G}_{n,\ell}:=\frac{(2n)!\Gamma(2\ell+\frac 3 2)}{(2\ell)!(n-\ell)!\Gamma(n+\ell+\frac 32)}\left(\frac{9}{4\pi^2}\right)^{n-\ell}.\label{const-jE}
\end{align}
Then for any fixed integers $m,n\geq 1$, any $\epsilon>0$, and any fundamental discriminant $\Delta$, we have
\begin{align}\label{asymp-main-thm}
{\rm Tr}_{\Delta,|t|}(j_{m}'(E_{2}^{*})^{2n})=(-1)^{n}\sumn_{\ell=1}^{n}\mathcal{G}_{n,\ell}\frac{(2\ell)!}{4^\ell \pi^{2\ell+1}}\mathcal{A}_{\ell,m} |t|^{n+\ell+\frac 12} L(2\ell+1,\chi_{t})+O_{\epsilon,\mathfrak{C}_{1},\dots,\mathfrak{C}_{n}}(|t|^{n+\frac{5}{12}+\epsilon}).
\end{align}    
The proof of \eqref{asymp-main-thm} is given in the Appendix~\ref{appendix1}.

\begin{remark}
\leavevmode
\begin{enumerate}
    \item Using the Shimura correspondence and dimension formulae, the remainder is identically zero for $n = 1, 2, 3$.
        \item As is evident from the Kohnen-Zagier formula, the traces of cycle integrals of cusp forms are related to the central $L$-values. It's a delicate problem to determine their exact formulas or non-vanishing.
    \item Choosing a specific value of $\epsilon$ in \eqref{asymp-main-thm}  and assuming that the constant term of the quasi-modular form $j_m'(E_2^*)^n$ is nonzero ({numerical experiments suggest that this might always hold}) yields
    \begin{align}
{\rm Tr}_{\Delta,|t|}(j_{m}'(E_{2}^{*})^{2n})=(-1)^n\frac{(2n)!}{4^n\pi^{2n+1}}  \mathcal{A}_{n,m}L(2n+1,\chi_t)|t|^{2n+\frac 12}+O_{\mathfrak{C}_{1},\dots,\mathfrak{C}_{n}}(|t|^{2n-\frac 12}).
 \end{align}
 For instance in the case $n=1$, we have \begin{align}
{{\rm Tr}_{\Delta,t}(j_m'(E_{2}^{*})^2)}=a_{0}(0) \frac{L(-2,\chi_\Delta)L(-2,\chi_\delta)}{\zeta(-5)}    \sumn_{d\mid f}\mu(d)\left(\frac{\delta}{d}\right)d^{2}\sigma_{2}\left(\frac{f}{d}\right)\in \Q.
\end{align}
\end{enumerate}
\end{remark}
\end{example}

\subsection{Structure of the paper and brief outline of the proofs} 
The paper is organized as follows. In Section 2, we provide certain preliminaries on nearly holomorphic and harmonic Maass forms, Rankin-Cohen brackets and holomorphic projection.  The following section presents the projection of Rankin–Cohen brackets  and twisted Shintani lift of nearly holomorphic forms, which are needed to prove Theorem~\ref{main-thm1}. Section~\ref{section-pf-1} proves Theorem~\ref{main-shifted-thm} and also studies the analytic properties of the shifted convolution series defined in this paper.  Next, in sections \ref{wt1-thm-sect} and \ref{section-pf-2}, we prove Theorem 1.2 and Theorem 1.3 respectively. The paper ends with two Appendices, which contains the proofs of examples 1 and 2 respectively.

The proofs of Theorems 1.1, 1.2, and 1.3 rely on the holomorphic projection for nearly holomorphic forms. In Theorems 1.1 and 1.2, we apply holomorphic projection to the product of a nearly holomorphic form $f$ and a harmonic Maass form $M_g$ that maps to the cusp form $g$ under the $\xi$ operator. In the special case of weight $K=2$ and depth one, the projection requires exponential decay at the cusps. The difficulty comes from the ${f_1}/{y}$ term (near $y=0$) in the Fourier expansion of $f$, which causes the projection integral to diverge. Exponential decay resolves this issue by forcing an arithmetic quantity to vanish: it combines shifted convolution series of the Fourier coefficients of $f_1$ and $g$ with a finite convolution of the Fourier coefficients of $f_1$ and $M_g^+$ (see Section \ref{proof-k2p1} for the details of the proof). Theorem 1.3 is a consequence of projecting the generating series of traces of nearly holomorphic forms constructed by \cite{Li-Zemel}.  For completeness and the reader's convenience, we present the arguments in detail, taking particular care with the underlying analytic steps, such as the interchange of limits. We feel that explicit justifications for these details may not always be easy to find in the literature, yet they are crucial for our arguments.  We therefore include brief, self-contained explanations of their validity.

\section{Notation, setting and preliminaries}\label{prem-sec}
Throughout, for $w\in\mathbb{C}\setminus\{0\}$, we fix the branch
\[
\sqrt{w}:=|w|^{1/2}e^{i\arg(w)/2},
\qquad -\pi<\arg(w)\leq\pi.
\]
For $n\in \N\cup \{0\}$, we put $(x)_n:=(x)(x+1)\dots(x+n-1)$ with $(x)_0:=1$. Let $k \in \frac{1}{2}\mathbb{Z}$. For
$A=\begin{psmallmatrix}a&b\\c&d\end{psmallmatrix}\in\mathrm{SL}_2(\mathbb{Z})$,
we set $(cz+d)^{-k}:=\bigl(\sqrt{cz+d}\bigr)^{-2k}$ for $z\in\mathbb{H}$. Let $r$ be a positive integer which we fix for the level of congruence subgroup $\Gamma_{0}(r)$ throughout the paper. If $k \notin \mathbb{Z}$, we assume $4 \mid r$. For any matrix $
\gamma=\begin{psmallmatrix}a&b\\c&d\end{psmallmatrix} \in \Gamma_0(r)$ and $\tau \in \mathbb{H}$, we define the multiplier $\nu_k(\gamma)$ and the weight $k$ automorphy factor $j_k(\gamma, \tau)$ as
\begin{equation}
j_k(\gamma, \tau) = \nu_k(\gamma) (c\tau + d)^k = 
\begin{cases} 
(c\tau + d)^k & \text{if } k \in \mathbb{Z}, \\ 
\left(\frac{c}{d}\right) \epsilon_d^{-2k} (c\tau + d)^k & \text{if } k \in \mathbb{Z} + \frac{1}{2},
\end{cases}
\end{equation}
where $\left(\frac{c}{d}\right)$ is the extended Jacobi symbol, and $\epsilon_d$ is defined as $1$ if $d \equiv 1 \pmod 4$ and $i$ if $d \equiv 3 \pmod 4$. 
Using this, we define the weight $k$ slash operator for a function $f: \mathbb{H} \to \mathbb{C}$ by
\begin{equation}
(f |_k \gamma)(\tau) := j_k(\gamma, \tau)^{-1} f(\gamma\tau).
\end{equation}
{We will suppress the notation of the multiplier in the slash operator as we only have to deal with the identity or the theta multiplier of weight $k$. Denote $\mathcal O(\mathbb H)$ by the $\mathbb{C}$-valued holomorphic functions on $\H$. Let $\gamma=\begin{psmallmatrix}a & b\\ c & d\end{psmallmatrix}\in \mathrm{GL}_2^+(\mathbb Q)$.  
The associated metaplectic double cover is
\[
\operatorname{Mp}_2(\mathbb Q)
=\{\widetilde{\gamma}=(\gamma,\phi)\;:\;
\gamma\in\mathrm{GL}_2^+(\mathbb Q),\ 
\phi\in\mathcal O(\mathbb H),\ 
\phi(\tau)^2=
(c\tau+d)/\sqrt{\det\gamma}\}.
\]
Multiplication is given by
\[
(\gamma_1,\phi_1)(\gamma_2,\phi_2)
=(\gamma_1\gamma_2,(\phi_1\circ\gamma_2)\phi_2).
\]
For $k\in\frac12\mathbb Z$, set
\[
(f\parallel_k(\gamma,\phi))(\tau)
=\phi(\tau)^{-2k}f(\gamma\tau).
\]
}Moreover, for a cusp $\mathfrak{a}$ of $\Gamma$, let $\sigma_\mathfrak{a}\in \SL_2(\R)$ be the scaling  matrix of $\mathfrak{a}$. We set the notation 
\begin{align}\label{cusp-slash}
  f_{\mathfrak{a}}  (\tau):=f\parallel_k\widetilde{\sigma}_{{\mathfrak{a}}}=(cz+d)^{-k}f(\sigma_{\mathfrak{a}}\tau)
\end{align}

\begin{definition}[Nearly Holomorphic Modular Form]\label{nearly-def}
A function $f: \mathbb{H} \to \mathbb{C}$ is a nearly holomorphic modular form of weight $k$ for  $\Gamma$ with multiplier $\nu$ and at most depth $p$ if it satisfies the following:
\begin{enumerate}
    \item For all $\gamma \in \Gamma$, we have $(f |_k \gamma)(\tau) = f(\tau)$.
    \item There exists an integer $p \ge 0$ and holomorphic functions $f_r: \mathbb{H} \to \mathbb{C}$ such that 
    \begin{equation}
    f(\tau) = \sumn_{i=0}^p \frac{f_i(\tau)}{y^i}, \quad \text{where } y = \operatorname{Im}(\tau),
    \end{equation}
    and similar expansion should hold at all the cusps of $\Gamma$ (i.e. $f|_k\sigma_\a(\tau)=\sumn_{j=0}^{p}\frac{f_{j,\a}(\tau)}{y^j}$) for holomorphic functions $f_{j,\a}$. 
    \item $f(\tau)$ has at most linear exponential growth at all the cusps of $\Gamma$.
\end{enumerate}
\end{definition}
Let $ {M}_{k}^{!,\leq p}(r)$ denote the space of nearly holomorphic modular forms of weight $k$ for $\Gamma$ of at most depth $p$. Moreover, we denote by $ {M}_{k}^{\leq p}(r)$ (resp. $ {S}_{k}^{\leq p}(r)$) the subspace of $ {M}_{k}^{!,\leq p}(r)$ that are bounded (resp. vanish) at the cusps. We also require harmonic Maass forms to construct the shifted convolution series, following the approach in \cite{mertens2016special}. 
\begin{definition}[Harmonic weak Maass form]\label{hmf-def}
A smooth function $f: \mathbb{H} \to \mathbb{C}$ is a harmonic weak Maass form of weight $k$ for $\Gamma$ with multiplier $\nu$ if it satisfies the following:
\begin{enumerate}
    \item For all $\gamma \in \Gamma$, we have $(f |_k \gamma)(\tau) = f(\tau)$.
    \item  $\Delta_kf(\tau) = 0$, where $\Delta_k$ is the weight $k$ hyperbolic Laplacian defined as
    \begin{equation}
    \Delta_k:=-v^2\left(\dfrac{\partial^2}{\partial u^2}+\dfrac{\partial^2}{\partial v^2}\right)+ik v\left(\dfrac{\partial}{\partial u}+\dfrac{\partial}{\partial v }\right).
    \end{equation}
    \item $f(\tau)$ has at most linear exponential growth at all the cusps of $\Gamma$.
\end{enumerate}
\end{definition}
The Fourier expansion of such an $f$ can be canonically decomposed into a holomorphic and a non-holomorphic part. Indeed, we have \cite[Lemma 4.3]{BringmannFolsomOnoRolen2017}
\begin{align}\label{F-exp-hmf}
    f(z)= \sumn_{m\gg-\infty}a_f^+(m)q^m+a_f^{-}(0)y^{1-k}+\sumn_{\substack{m\ll\infty\\m\neq0}}  {a_f^{-}(m)}\Gamma(1-k,-4\pi m y)q^{m}.
\end{align}
The plus and minus sign indicates the coefficients of holomorphic and non-holomorphic parts respectively. We denote the space of such forms by $H_{k}(r)$. Given a Dirichlet character $\chi$ modulo $r$, we denote by $H_k(r,\chi_r)$ the space of harmonic Maass forms of weight $k$, level $r$, and character $\chi_r$, with the transformation law replaced by $(f|_k\gamma)(\tau)=\chi(d)f(\tau)$, where $d$ is the lower-left entry of $\gamma$. Harmonic Maass forms that are holomorphic on $\mathbb{H}$ are called weakly holomorphic forms, denoted by $M_{k}^{!}(r)$. Indeed, the Fourier expansion at infinity then takes the form $f(z)= \sumn_{m\gg-\infty}a_f^+(m)q^m$, with analogous expansions at all other cusps.

The following lemma constructs weakly holomorphic modular forms of half-integral weight with prescribed principal parts at any cusp of \(\Gamma_0(4)\). We will use it later to study holomorphic projection for forms of half-integral weight. This setting, which is our requirement, seems not to be written down in the literature. For analogous constructions in other settings at the cusp \(\infty\), see  \cite[p. 579]{DJ2008} and \cite[Lemma 2.2]{Bringmann2013}. Probably this may find use elsewhere as well.

\begin{lem}\label{prescribed-principal-weakly}
 Let $2<k\in \frac{1}{2}+\Z,\mathfrak{a}\in \{0,\frac{1}{2},\infty\}$ and $0\geq\nu \in \Z+\alpha_{\mathfrak{a}} $. Then there exists $Q_{\mathfrak{a},\nu}\in M_{k}^{!}(4)$ such that 
 \begin{align}\label{growth-nuth-poincare}
Q_{\mathfrak{a},\nu}\parallel_{k}\widetilde{\sigma}_{\mathfrak{b}}(x+iy)=\delta_{\mathfrak{a},\mathfrak{b}}q^\nu+O
_k(y^{1-k})\quad \quad (\text{as }y\to\infty) .    \end{align}
\end{lem}

\begin{proof}
For odd $m$, denote $k=m/2$ and $\widetilde{\sigma}_{\a}=({\sigma}_{\a},\phi_\a)$. Moreover, we consider width-normalizing scaling matrices of cusps
\begin{equation}
\sigma_\infty = \mathrm{Id},\quad
\sigma_0 = \left(
\begin{array}{cc}
0 & -\frac{1}{2} \\
2 & 0
\end{array}
\right),\quad
\sigma_{\frac{1}{2}} = \left(
\begin{array}{cc}
1 & 0 \\
2 & 1
\end{array}
\right).
\end{equation}
so that $\sigma_\a^{-1}\Gamma_\a\sigma_\a=\{\pm T^n:n\in \Z\}$, where $\Gamma_{\a}:=\{\gamma\in \Gamma_0(4):\gamma\a=\a\}$. We also recall \eqref{cusp-slash}.  Define the seed $\psi_{\a,\nu}(\tau):=q^{\nu}\parallel_k\widetilde{\sigma}_{\a}^{-1}$ and denote $\theta$ by the classical Jacobi theta function. First, we show that $\psi_{\a,\nu}$ is invariant with respect to $\Gamma_{\a} $. To see this, note that by the definition of $\psi_{\a,\nu}$ and \eqref{cusp-slash}
\begin{align}
\frac{\psi_{\a,\nu}(\sigma_\a \tau)}{\theta^m(\sigma_\a \tau)}=\frac{q^\nu}{\theta^m_{\a}(\tau)}.\label{ratio-id}    
\end{align}
Denote $\gamma_\a:=\sigma_\a T\sigma_\a^{-1}$. A small computation using $\sigma_\a(z+1)=\gamma_\a\sigma_\a z$ and the transformation of $\theta$ gives 
$\theta_{\a}^m(\tau+1)=e^{2\pi i \alpha_\a}\theta_\a(\tau)$,
where $\alpha_\a=1$ for $\a\in\{\infty,0\}$, otherwise $\alpha_\a\equiv k/2\pmod{1}.$ Using this, \eqref{ratio-id} and $\gamma\sigma_\a \tau=\sigma_\a(\tau+n)$, we have $\psi_{\a,\nu}(\gamma\sigma_\a z)=\theta^m(\gamma\sigma_\a z)\theta^{-m}(\sigma_\a z)\psi_{\a,\nu}(\sigma_\a z)$.
Since $w:=\sigma_\a \tau$ ranges over all $w\in \H$ when $\tau\in \H$, we get $\psi_{\a,\nu}(\gamma w)={\theta^m(\gamma w)}{\theta^{-m}(w)}\psi_{\a,\nu}(w)$. Using this, we get $\psi_{\a,\nu}(\tau)|_{k}\gamma=\psi_{\a,\nu}(\tau)$. Therefore, we define 
\begin{align}
Q_{\a,\nu}(\tau):=\sumn_{\gamma\in \Gamma_\a\setminus \Gamma_0(4)}\psi_{a,\nu}|_{k}\gamma (\tau) .   
\end{align}
Right multiplication permutes the cosets, therefore $Q_{\a,\nu}|_{k}\gamma(\tau)=Q_{\a,\nu}|_{k}(\tau)$ for all $\gamma\in \Gamma$. Choose a cusp $\b$, then we have 
\begin{align}
&Q_{\a,\nu}   \parallel_{k}\widetilde{\sigma}_{\mathfrak{b}} (\tau){=}\sumn_{\gamma\in \Gamma_\a\setminus \Gamma_0(4)}\nu_{k}(\gamma)^{-1}q^\nu\parallel_k\widetilde{\sigma}_{\a}^{-1}\widetilde{\gamma}\widetilde{\sigma}_{\b}=\sumn_{\gamma\in \Gamma_\a\setminus \Gamma_0(4)}\nu_{k}(\gamma)^{-1}(c'\tau+d')^{-k}\exp\left(2\pi i \nu\left(\frac{a'\tau+b'}{c'\tau+d'}\right)\right).
\end{align}
where ${\sigma}_{\a}^{-1} {\gamma}{\sigma}_{\mathfrak{b}}=\begin{psmallmatrix}
   a'&b'\\c'&d' 
\end{psmallmatrix}$. 
Thus, we have (cf. \cite[\S 3.1]{Iwaniec1997})
\begin{align}
Q_{\a,\nu}   \parallel_{k}\widetilde{\sigma}_{\mathfrak{b}} (\tau)-\delta_{\a,\b}q^\nu =   \sumn_{\substack{\gamma\in \Gamma_\a\setminus \Gamma_0(4)\\c'\neq0}}\nu_{k}(\gamma)^{-1}(c'\tau+d')^{-k}\exp\left(2\pi i \nu\left(\frac{a'\tau+b'}{c'\tau+d'}\right)\right) \le 
\sumn_{0\neq c',d'\in \Z}|c'\tau+d'|^{-k}.
\end{align}
The lattice sum above can be bounded by $O_{k}(y^{1-k})$ (see the standard estimate of non-holomorphic Eisenstein series in \cite[p. 289]{gross1986heegner}). This establishes \eqref{growth-nuth-poincare} and also gives holomorphicity of $Q_{\a,\nu}\parallel_k\widetilde{\sigma}_{\mathfrak{b}}$ on $\H$. The only thing left is to show that $Q_{\a,\nu}\parallel_k\widetilde{\sigma}_{\mathfrak{b}}$ is meromorphic at cusps. To see this, consider $M(\tau):=Q_{\a,\nu}\parallel_k\widetilde{\sigma}_{\mathfrak{b}}(\tau)-\delta_{\a,\b}q^\nu$. Observe that using $\sigma_\b(\tau+1)=\gamma_\b\sigma_\b \tau$, and the modularity of  $Q_{\a,\nu}$ and $\theta^m$, we have
\begin{align}
\frac{Q_{\a,\nu}\parallel_k\widetilde{\sigma}_{\mathfrak{b}}(\tau+1)}{\theta^m_{\b}(\tau+1)}=\frac{Q_{\a,\nu}\parallel_k\widetilde{\sigma}_{\mathfrak{b}}(\tau)}{\theta^m_{\b}(\tau)}.
\end{align}
Using the transformation of $\theta^m_{\b}$ under $\tau \to \tau+1$ in the above gives $Q_{\a,\nu}\parallel_k\widetilde{\sigma}_{\mathfrak{b}}(\tau+1)=e^{2\pi i \alpha_\b}Q_{\a,\nu}\parallel_k\widetilde{\sigma}_{\mathfrak{b}}(\tau)$. Consequently, $M(\tau+1)=e^{2\pi i \alpha_\b}h(\tau)$ and, by definition, $M$ is holomorphic. This results in
$ \displaystyle M(\tau)=\sumn_{\mu\in \Z+\alpha_\b}c_{\b}(\mu)q^\mu$.  
However, using the definition of $M$, $c_{\b}(\mu)=e^{2\pi \mu y}\int_0^1M(\tau)e^{-2\pi i \mu x}\,dx $ and \eqref{growth-nuth-poincare}, we have $c_{\a}(\mu)=0$ for $\mu\leq 0$. This gives the meromorphcity of $Q_{\a,\nu}\parallel_k\widetilde{\sigma}_{\mathfrak{b}}$ at cusps.
\end{proof}

\subsection{Rankin-Cohen Brackets}\label{section-rc-brakcet}
The usual differential operator $\mathbf{D}=q\tfrac{d}{dq} $ does not, in general, preserve the modularity of modular forms. As a result, taking derivatives of products of modular forms typically produces expressions that are no longer modular. To address this issue, one employs Rankin--Cohen brackets, a family of bilinear differential operators that preserves modularity and provide a natural extension of the ordinary product of modular forms. Specifically, they are bilinear differential operators that take pairs of modular forms as input and produce modular forms as output. They were introduced independently by Rankin \cite{rankin1956construction} and by Cohen \cite{Cohen}. 
\begin{definition}\label{rc-bracket-def}
Let $f, g : \mathbb{H} \to \mathbb{C}$ be smooth functions on the upper half-plane of weights $k, \ell \in \frac{1}{2}\mathbb{\Z}$ for $\Gamma_{0}(r)$. For a non-negative integer $\nu$, the $\nu$th Rankin--Cohen bracket of $f$ and $g$ by is defined by
\begin{align}
[f, g]_\nu := 
\sumn_{\mu = 0}^{\nu} (-1)^\mu
\binom{k + \nu - 1}{\nu - \mu}
\binom{\ell + \nu - 1}{\mu}
{\bf D}^{\mu}f
{\bf D}^{\nu - \mu}g.
\end{align}
\end{definition}
These brackets are equivariant under the slash action in the following sense (see Theorem 7.1 in \cite{Cohen} for a general statement).

\begin{thm}[Cohen]
\label{thm:cohen}
Let $f$ and $g$ be functions as in Definition \ref{rc-bracket-def}, of  weights $k,\ell\in \frac{1}{2}\mathbb{\Z}$, respectively. Then the $\nu$-th Rankin--Cohen bracket is equivariant under the slash action. More precisely,
\begin{equation}
    [(f|_k\gamma), (g|_\ell\gamma)]_\nu = ([f, g]_\nu)|_{k+\ell+2\nu}\gamma
\end{equation}
for all $\gamma \in \Gamma$. In particular, when $f$ and $g$ are modular forms of weights $k$ and $\ell$, the bracket $[f, g]_\nu$ is itself a modular form of weight $k+\ell+2\nu$ for $\Gamma$.
\end{thm}

\subsection{Holomorphic Projection}
The technique of holomorphic projection was initially introduced by Sturm \cite{sturm1980projections} and subsequently refined by Gross and Zagier~\cite{gross1986heegner} in their work on Heegner points and $L$-function derivatives. This technique continues to be a subject of active recent study and has found continued use in the literature.
\begin{definition}[Holomorphic Projection]\label{hol-proj-def}
Let \( g : \mathbb{H} \to \mathbb{C} \) be a (not necessarily holomorphic) modular form of half-integral weight \( k \geq2\) on \( \Gamma_0(r)\) with Fourier expansion
$g(\tau) = \sumn_{m \in \mathbb{Z}} b_g(m, y) \, q^m$.
For each cusp \(\{ \lambda_j\}_j \) of \( \Gamma_0(r) \), choose width-normalized scaling matrix \( \sigma_j \in {\rm SL}_2(\mathbb{\R}) \) such that \(  \lambda_j = \sigma_ji\infty \). Moreover, fix $\lambda_1:=i\infty$ and $\sigma_1:={\rm Id}$.
\begin{enumerate}
    \item Assume that for every cusp \( \lambda_j \) of \( \Gamma_0(r) \), there exists some $\alpha_{\lambda_j}\in \Q$ and a finite Fourier polynomial \(H_{\lambda_j}(\tau)=\sumn_{\nu\in \Z+\alpha_{\lambda_j}, \ \nu\leq 0} h_{{\lambda_j}}(\nu)q^{\nu}\) for which
\[
g\parallel_{k}\widetilde{\sigma}_j(\tau)-H_{\lambda_j}(\tau) = O(y^{-\rho_j})
\]
for some \( \rho_j>0 \) as $y\to \infty $ uniformly for $x\in [0,1]$.
    \item For all \( m > 0 \), $b_g(m, y) = O(y^{2 - k}) \,\, \text{as } y \to 0.$
\end{enumerate}
Then the \emph{regularized holomorphic projection} of \( g \) is defined by 
\begin{align}
(\pi_{\mathrm{hol}}^{\rm reg} g)(\tau) := H_{i\infty}(q) + \sumn_{m = 1}^{\infty} d(m) \, q^m,\quad \text{with}\,\,\, d(m) :=\lim_{s\to 0} \frac{(4\pi m)^{k - 1}}{\Gamma(k - 1)} \int_0^{\infty} b_g(m, y) \, e^{-4\pi m y} \, y^{k - 2-s} \, dy\label{proj-coeff-form}
\end{align}
for all \( m > 0 \).
\end{definition}
Set ${M_{2}}^{!, \mathcal Q}(r):=\mathbb{C}E_2\oplus M_{2}^{!}(r)$ and ${M_{k}}^{!, \mathcal Q}(r):={M_{k}^{!}(r)}$ for $k>2$, where $M_k^{!}(r)$ denotes the space of weakly holomorphic modular forms of level $r$. For  forms  $f,g\in M_{k}^{!}(4)$, we define (whenever the limit exists)
\begin{align}
 \langle g,f\rangle^{reg}:=\lim_{T\to\infty} \int\nolimits_{\mathcal F_T}g(\tau)\bar{f}(\tau) y^k\frac{dx\,dy}{y^2}  ,
\end{align}
where $\mathcal F_{T}:=\bigcup_{\gamma\in \Gamma_0(4)\backslash{\rm SL}_{2}(\Z)}\gamma F_T$ denotes the truncated fundamental domain for $\Gamma_0(4)$, and $F_T:=\{\tau\in \H:\ |u|\leq \frac{1}{2},\ |\tau|\geq 1,\ v\leq \frac{1}{2}\}$. This regularization was first introduced by Petersson \cite{Pet.54} and was later rediscovered and extended by Borcherds \cite{Bor.98} and, independently, by Harvey and Moore \cite{HM.96}. We record the following properties of holomorphic projection below (see \cite[Proposition 3.2]{mertens2016special}).
\begin{proposition}\label{proj-prop}
Let $g$ be as in the Definition \ref{hol-proj-def}. The following is true. 
\begin{enumerate}
    \item  If $g$ is holomorphic, then $ \pi_{\mathrm{hol}}\, g=g$.
    \item  $\pi_{\mathrm{hol}}^{\rm reg} g\in {M_{k}}^{!, \mathcal Q}(r)$.
    \item$ \langle \pi_{\mathrm{hol}}^{\rm reg} g,f  \rangle^{\rm reg}=\langle g,f\rangle^{\rm reg}$ for all $g\in S_k(r)$.
\end{enumerate}
\end{proposition}
\begin{proof}
The proof for $k\in \Z$ is discussed in \cite[Proposition 3.2]{mertens2016special}.  We outline the proof here for $k\in \frac{1}{2}+\Z$.  Let $f\in M_{k}^{!}(4)$. First we note that corresponding to each cusp $\mathfrak{a}\in \{0,\frac{1}{2},\infty\}$, there exists $\alpha_\mathfrak{a}\in \Q$ such that $f_{\mathfrak{a}}(z)=\sumn_{n\in \Z+\alpha_{\mathfrak{a}}}c_{\a}(n)q^n$.
Next, using $Q_{\a,\nu}$ as in Lemma \ref{prescribed-principal-weakly} and the Fourier polynomial corresponding to $g$, consider
\begin{align}\label{V-def}
  V(\tau):=\sumn_{\a\in \{i\infty,\frac{1}{2},0\}}\sumn_{\substack{\nu\in \Z+\alpha_\a\\\nu\leq 0}} h_{\a}(\nu)Q_{\a,\nu} .
\end{align}
With this in hand, define $R:=g-V$. Then, by Lemma \ref{prescribed-principal-weakly} together with hypothesis (1) in the Definition \ref{hol-proj-def} applied to $g$, we get 
\begin{align}
&(R\parallel_k\widetilde\sigma_\a)(x+iy)=O(y^{-\eta})
 \qquad(y\to\infty) ,\label{R-growth}
\end{align}
for some $\eta>0$. Also, as $g$ satisfies hypothesis (2) in the Definition \ref{hol-proj-def}, the definition of $R$ ensures $R$ satisfies $(2)$ as well. Therefore, the function $R$ is modular of weight $k$ and satisfies (1) and (2) in the Definition \ref{hol-proj-def}. To show the modularity of $\pi_{\mathrm{hol}}^{\rm reg}g$, we require the following lemma. 
\end{proof}

\begin{lem}\label{unfold-decay-lem}
Let $g$ be as in the Definition \ref{hol-proj-def} and $V$ as in \eqref{V-def}. For each $n\geq 1$, let $P_n\in S_{k}(4)$ be the Poincar\'e series associated with the seed $q^n$. Set $R:=g-V$, which is modular of weight $k$ and satisfies conditions (1) and (2) of Definition \ref{hol-proj-def}. Writing its Fourier expansion as $R(z)=\sumn_{m\in \Z}b_R(m,y)q^m$, we obtain
\begin{align}
 \langle R,P_n\rangle=\int_{0}^{\infty}b_R(n,y)e^{-4\pi ny}y^{k-2}\,dy.
\end{align}
\end{lem}
\begin{proof}
We would like to prove this by using the standard unfolding argument. However, the growth of $R$ may not be sufficient to justify the interchange of summation and integral in $\langle R,P_n\rangle$. (E.g. for a cusp form $f$, we can take $\eta=k/2$ in Condition~(1) of Definition~\ref{hol-proj-def}, and it is well-known to work well. But here $\eta>0$ is arbitrary.). To bypass this, we consider
\begin{align}
\mathrm A_{n}(z):=\sumn_{\gamma\in\Gamma_\infty\setminus\Gamma}y^{\frac{k}{2}}e^{-2\pi  ny}|_{0}\gamma=    \sumn_{\gamma\in\Gamma_\infty\setminus\Gamma}{\rm Im}(\gamma z)^{\frac{k}{2}}e^{-2\pi n {\rm Im}(\gamma z)}.
\end{align}
Note that 
$\mathrm A_{n}(\sigma_\a z)= y^{\frac k2}\sumn_{\substack{\gamma\in\Gamma_\infty\setminus\Gamma\\}} |c'z+d'|^{-k}\exp\left(-\frac{2\pi ny}{|c'z+d'|^2}\right) \ll \delta_{\a,\infty}y^{\frac k2}e^{-2\pi n y}+y^{1-\frac k2},$
where $\gamma\sigma_\a=\begin{psmallmatrix}
   a'&b'\\c'&d' 
\end{psmallmatrix}$ and we use the similar bottom row estimate as done in the proof of Lemma \ref{prescribed-principal-weakly}. Moreover, using \eqref{R-growth}, we have 
\begin{align}
 |R(\sigma_\a z)|{\rm Im}(\sigma_\a z)^{\frac{k}{2}}=y^{\frac k2}|R\parallel_k\sigma_\a(z)|\ll y^{\frac k2-\eta}  .
\end{align}
The last two estimates gives the following integral at the cusp $\a$:
\begin{align}
 \int\nolimits_{Y}^{\infty}\int\nolimits_{0}^{1}  |R(\sigma_\a z)|{\rm Im}(\sigma_\a z)^{\frac{k}{2}}  \mathrm A_{n}(\sigma_\a z)\frac{dx dy}{y^2}\ll\int\nolimits_{Y}^{\infty}\int\nolimits_{0}^{1}(\delta_{\a,\infty}y^{k-\eta-2}e^{-2\pi n y}+y^{-1-\eta})\,{dx dy}<\infty.
\end{align}
Therefore, we get $\int\nolimits_{\Gamma\setminus \H}y^{\frac k2}|R(z)| \mathrm A_{n}( z)\frac{dxdy}{y^2}   <\infty.$ Unfolding with respect to $\mathrm A_{n}$ in this integral gives \begin{align}\label{abs-value-second}
 \int\nolimits_{0}^{\infty}\int\nolimits_{0}^1 |R(z)|e^{-2\pi n y}y^{k-2}dxdy<\infty. 
\end{align}
Now consider $\langle R, P_n \rangle$. Fubini's theorem allows us to swap summation and integration as long as the resulting expression converges absolutely. Therefore, the interchange imply that $\langle R,P_n\rangle$ equals
\begin{align}
\sumn_{\Gamma_\infty\setminus\Gamma} \int_{\Gamma\setminus \H}R(z)\overline{j_{k}(\gamma,\tau)^{-1}e^{2\pi i n{\gamma z}}}y^k\frac{dxdy}{y^2} =\int\nolimits_{0}^{\infty}\int\nolimits_{0}^{1}R(z)e^{-2\pi i n\bar{z}}y^k\frac{dxdy}{y^2}.\label{unfold-arg-rpn}
\end{align}
However, the absolute value of the right-hand side above coincides with \eqref{abs-value-second}; since this converges, the interchange is justified. Finally, the right-hand of \eqref{unfold-arg-rpn} equals  $\int_{0}^{\infty}b_{R}(n,y)e^{-4\pi ny}y^{k-2}dy$ when we plug the Fourier expansion of $R$. This proves the claim.
\end{proof}
Using Riesz Representation theorem, there exists unique $U\in S_k$ such that $\langle U,f\rangle=\langle R,f\rangle$ for every $f\in S_k$.  Then using the Petersson coefficient formula and Lemma \ref{unfold-decay-lem}, we have
\begin{align}\label{equ-h-r-coeff}
b_{U}(n)=\frac{(4\pi n)^{k-1}}{\Gamma(k-1)}\langle U,P_n\rangle= \frac{(4\pi n)^{k-1}}{\Gamma(k-1)}\langle R,P_n\rangle =\frac{(4\pi n)^{k-1}}{\Gamma(k-1)}  \int_{0}^{\infty}a_{R}(n,y)e^{-2\pi ny}y^{k-2}dy. 
\end{align}
By \eqref{V-def}, at infinity, we have 
$ \displaystyle V(\tau)=H_\infty(z)+ \sumn_{m\geq 1}v(m)q^m$. As $g=R+V$, this gives for $m\geq 1$
$\displaystyle a_g(m,y)=a_R(m,y)  +v(n)$. Using this in the projection formula \eqref{proj-coeff-form} results in 
\begin{align}
 d(m) =\frac{(4\pi m)^{k - 1}}{\Gamma(k - 1)} \int_0^{\infty} b_g(m, v) \, e^{-4\pi m v} \, v^{k - 2-s} \, dv=v(m)+  \frac{(4\pi m)^{k-1}}{\Gamma(k-1)}  \int_{0}^{\infty}a_{R}(m,v)e^{-2\pi mv}v^{k-2}dv. 
\end{align}
Using \eqref{equ-h-r-coeff} in the above gives $d(m)= v(m) +b_U(m) $. It follows using the definition of holomorphic projection
\begin{align}\label{hol-proj-mod-eq}
(\pi_{\mathrm{hol}}^{\rm reg} g)(\tau)= H_{i\infty}(\tau)+   \sumn_{m\geq 1}d(m)q^m=V(\tau)+U(\tau)\in M_{k}^{!}.
\end{align}
This establish (2) of the Proposition. (1) is immediate from \eqref{proj-coeff-form}. To show (3), let $f$ be a cusp form. Then using \eqref{hol-proj-mod-eq},  we have
\begin{align}\label{hol-proj-in-prod}
\langle \pi_{\mathrm{hol}}^{\rm reg} g,f\rangle^{reg}=\langle V+U,f\rangle^{reg}=\langle V,f\rangle^{reg}+\langle U,f\rangle = \langle V,f\rangle^{reg}+\langle R,f\rangle =\langle g,f\rangle     
\end{align}

{
\begin{thm}{(Proposition 6.2 in \cite{gross1986heegner})}\label{decay-lemma}
 Let $g$ be a real-analytic modular form of weight 2 for $\Gamma_0(r)$ with the Fourier expansion $\sumn_{m \in \mathbb{Z}} b_g(m, y) \, q^m$ and decays exponentially at cusps. Then 
 \begin{align}
  b(m):=\lim_{\substack{s\to 0\\{\rm Re}(s)<0}} 4\pi m \int_0^{\infty} b_g(m, y) \, e^{-4\pi m y} \, y^{-s} \, dy \quad \quad (m\geq 1)
 \end{align}
 exists and $\pi_{\mathrm{hol}}g(\tau):=\sum\limits_{m=1}^{\infty}b(m)q^m\in S_{2}(r)$ that satisfies $\langle g,f \rangle=\langle \pi_{\mathrm{hol}}g ,f\rangle$ for all $f\in S_2(r)$.
\end{thm}
\begin{proof}
The proof follows directly from the arguments given in \cite[Proposition 6.2]{gross1986heegner}, and we provide that account here for completeness. For \({\rm Re}(s)<0\) and \(m\geq 1\), define the regularized Poincaré series
$$P_{m,s}(z):=\sum_{\gamma\in\Gamma_\infty\backslash\Gamma_0(1)}y^{-s}e^{2\pi i m z}|_2\gamma.$$
By Hecke’s trick, this series tends to \(P_m\in S_2(r)\) as \(s\to 0\). The exponential decay at the cusps of $g$ ensures that $b_g(m,y)\ll y^{-1}$ as $y\to 0+$, and using the standard unfolding, we obtain 
\begin{align}\label{g-pn}
 \langle g,P_{m,\bar{s}}\rangle=\int_{0}^{\infty}b_g(m,y)e^{-4\pi m y}y^{-s}dy \quad\quad ({\rm Re}(s)<0) .  
\end{align}
By Riesz representation theorem, there exists a unique $\mathcal{S}\in S_{2}(r)$ such that $\langle g,f \rangle=\langle \mathcal{S},f\rangle$ for all $f\in S_{2}(r)$. Writing $\mathcal{S}(\tau)=\sum_{t=1}^{\infty}b(t)q^t$, we obtain again by unfolding 
\begin{align}\label{s-pn}
\langle \mathcal{S},P_{m,\bar{s}}\rangle=\frac{\Gamma(1+\bar{s})}{(4\pi m)^{1+\bar{s}}}b(m)    \quad\quad ({\rm Re}(s)<0) .  
\end{align}
Using \eqref{g-pn} and \eqref{s-pn}, we get (see \cite[p. 296]{gross1986heegner})
\begin{align}
\lim _{\substack{s\to 0\\{\rm Re}(s)<0}}\int_{0}^{\infty}b_g(m,y)e^{-4\pi m y}y^{-s}dy =\lim _{\substack{s\to 0\\{\rm Re}(s)<0}}\langle g,P_{m,\bar{s}}\rangle=\langle g,P_m\rangle=\langle \mathcal{S},P_m \rangle=\lim _{\substack{s\to 0\\{\rm Re}(s)<0}} \langle\mathcal{S},P_{m,\bar{s}}\rangle=\frac{b(m)}{4\pi m },
\end{align}
where in the second and fourth equality, we use $P_{m,\bar{s}}\rightarrow P_{m}$ in $L^2(\Gamma_0(1)\backslash{\H})$ as $s\to 0$ (see \cite[Corollary 9.1]{KM} with $m=1$ and $\kappa=2$). This proves the claim by defining $\pi_{\mathrm{hol}}g:=\mathcal{S}$.
\end{proof}
 }

We wish to determine the Rankin-Cohen bracket of nearly holomorphic modular forms. For this, we compute the action of ${\bf D}$ operator on nearly holomorphic modular forms. 
\begin{lem}\label{lemma-D-near}
Let $f\in  {M}_{k}^{!,\leq p}(r)$ given by $ f(\tau)=\sumn_{j=0}^{p}\frac{f_j(\tau)}{y^j} .$
For $n\in \N\cup\{0\}$, we have the formula 
$${\bf D}^{n}f(\tau)=\sumn_{j=0}^{p}\sumn_{t=0}^{n}\binom{n}{t}{\bf D}^{n-t}f_j\frac{(j)_t}{(4\pi)^t}y^{-j-t}.    $$
\end{lem}

\begin{lem}\label{bracket-nearly-lemma}
Let $f_1(\tau)\in  {M}_{k_1}^{!,\leq p_1}(r)$ and $f_{2}(\tau)\in  {M}_{k_2}^{!,\leq p_2}(r)$  with Fourier expansions as in \eqref{gen-f-exp-nearrly} along the the Fourier coefficients $a_j(n)$ and $b_j(n)$ respectively. Assume $A_{j}(\tau)=\sumn_{n\gg-\infty}a_{j}(n)q^n$ and $B_{\ell}(\tau)=\sumn_{n\gg-\infty}b_{\ell}(n)q^n$ for $1\leq j \leq p_1$ and $1\leq \ell\leq p_2$. For $\nu\geq 0$, we have 
\begin{align}
[f_1,f_2]_{\nu}(\tau)&=\sumn_{t\gg-\infty}\Bigg(\sumn_{n+m=t}\Bigg(\sumn_{\mu=0}^{\nu}((k_1,k_2))_{\nu,\mu}\sumn_{j=0}^{p_1}\sumn_{\ell=0}^{p_2}\sumn_{s=0}^{\nu}\frac{y^{-(j+\ell+s)}}{(4\pi)^s}\mathfrak{c}_{s,\nu,\mu}(j,\ell,m,n) a_{j}(n)b_{\ell}(m)\Bigg)q^t.
\end{align}
where $((k_1,k_2))_{\nu,\mu}:=(-1)^{\mu}\binom{k_1+\nu-1}{\nu-\mu}\binom{k_2+\nu-1}{\mu}$ and
\begin{align} \label{csnu-def}
&\mathfrak{c}_{s,\nu,\mu}(j,\ell,m,n):=\sumn_{r=\max{0,s-\nu+\mu}}^{\min{s,\mu}}\binom{\nu-\mu}{s-r}\binom{\mu}{r}(j)_{s-r}(\ell)_{r}n^{\nu-\mu-s+r}m^{\mu-r}.
\end{align}
\begin{proof}
Using the definition of Rankin-Cohen brackets from \eqref{rc-bracket-def} and Lemma \ref{lemma-D-near} shows that  $[f_1,f_2]_{\nu}(\tau)$ equals
\begin{align}
 &\sumn_{\mu=0}^{\nu}((k_2,k_2))_{\nu,\mu}\sumn_{j=0}^{p_1}\sumn_{\ell=0}^{p_2}\sumn_{s=0}^{\nu}\frac{y^{-(j+\ell+s)}}{(4\pi)^s}\sumn_{r=\max{0,s-\nu+\mu}}^{\min{s,\mu}}\binom{\nu-\mu}{s-r}\binom{\mu}{r} (j)_{s-r}(\ell)_{r}{\bf D}^{\nu-\mu-s+r}(A_{j}(\tau)){\bf D}^{\mu-r}(B_{\ell}(\tau)).
\end{align}
Finally, using the action of ${\bf D}$ on the Fourier expansions of $A_j$ and $B_\ell$ proves the claim.
\end{proof}

\end{lem}
\begin{corollary}\label{bracket-nearly}
Let $f_1(\tau)\in  {M}_{k_1}^{!,\leq p_1}(r)$ and $f_{2}(\tau)\in  {M}_{k_2}^{!,\leq p_2}(r)$. Then 
\begin{align}
  [f,g]_{\nu}\in    {M}_{k_1+k_2+2\nu}^{!,\leq p_1+p_2+\nu}(r).
\end{align}
\end{corollary}
\begin{proof}
The modularity follows from Theorem \ref{thm:cohen}. Moreover, it follow using \eqref{cusp-slash} and \cite[Theorem 7.1]{Cohen} that 
\begin{align}\label{equiv-scaling-bracket}
([f_1,f_2]_{\nu})_{\mathfrak{a}}=[(f_1)_{\mathfrak{a}}, (f_1)_{\mathfrak{a}}]_{\nu}.   
\end{align}
Since $(f_1)_{\mathfrak{a}}$ and $(f_2)_{\mathfrak{a}}$ satisfy property (2) of Definition \ref{nearly-def}, it follows from \eqref{equiv-scaling-bracket} and Lemma \ref{bracket-nearly-lemma} that $([f_1, f_2]_{\nu})_{\mathfrak{a}}$ also satisfies this property. Furthermore, the linear exponential growth is established by using the Fourier expansion from Lemma \ref{bracket-nearly-lemma} into \eqref{equiv-scaling-bracket}.
\end{proof}

\section{Holomorphic projection of Rankin-Cohen brackets of nearly holomorphic forms}
Set ${M_{2}}^{\mathcal Q}(r):=\mathbb{C}E_2\oplus M_{2}(r)$ and ${M_{k}}^{\mathcal Q}(r):={M_{k}}(r)$ for $k>2$. We next establish a general theorem on the projection of Rankin-Cohen brackets of nearly holomorphic forms and use a special case to prove Theorem \ref{main-thm1}.
\begin{thm}\label{hol-proj-bracket-main}
Let $f_1(\tau)\in  {M}_{k_1}^{\leq p_1}(r)$ and $f_{2}(\tau)\in  {M}_{k_2}^{\leq p_2}(r)$. We have 
\begin{align}
(\pi_{\mathrm{hol}} [f_1,f_2]_{\nu})(\tau) \in\begin{cases} S_{k_1+k_2+2\nu}(r) & {\rm if}\,\, \nu>0 \text{ and }k_1+k_2>0,\\
{M_{k_1+k_2}}^{\mathcal Q}(r) & {\rm if}\,\, \nu=0 \text{ and }k_1+k_2\geq 2.\\
\end{cases}
\end{align}
More precisely, with the conditions on $k_1,k_2$ as above, we have (with $\mathfrak{c}_{s,\nu,\mu}(j,\ell,m,n)$ as in \eqref{csnu-def})
\begin{align}
&(\pi_{\mathrm{hol}} [f_1,f_2]_{\nu})(\tau)=\delta_{\nu=0}a_{0}(0)b_{0}(0)+\tfrac{1}{\Gamma(k_1+k_2+2\nu-1)}\sumn_{t\geq1}\Bigg(\sumn_{n+m=t}\Bigg(\sumn_{\mu=0}^{\nu}((k_2,k_2))_{\nu,\mu}\sumn_{j=0}^{p_1}\sumn_{\ell=0}^{p_2}\sumn_{s=0}^{\nu}\\
&\times \tfrac{\Gamma(k_1+k_2+2\nu-j-\ell-s-1)(4\pi t)^{j+\ell+s}}{(4\pi)^s}\mathfrak{c}_{s,\nu,\mu}(j,\ell,m,n)\Bigg) a_{j}(n)b_{\ell}(m)\Bigg)q^t.
\end{align}
\end{thm}
\begin{proof}
Using Lemma \ref{bracket-nearly-lemma} for $f_1,f_2$ as in the theorem, we have 
 \begin{align}
[f_1,f_2]_{\nu}(\tau)&=\sumn_{t\geq0}\Bigg(\sumn_{n+m=t}\Bigg(\sumn_{\mu=0}^{\nu}((k_2,k_2))_{\nu,\mu}\sumn_{j=0}^{p_1}\sumn_{\ell=0}^{p_2}\sumn_{s=0}^{\nu}\frac{y^{-(j+\ell+s)}}{(4\pi)^s}\mathfrak{c}_{s,\nu,\mu}(j,\ell,m,n)\Bigg) a_{j}(n)b_{\ell}(m)\Bigg)q^t. \label{br-near}
\end{align}
We note the constant term (coefficient of $q^0$) in \eqref{br-near} is
\begin{align}\label{constant-bracket}
\frac{y^{-\nu}}{(4\pi)^{\nu}}\sumn_{\mu=0}^{\nu}((k_2,k_2))_{\nu,\mu}\sumn_{j=0}^{p_1}\sumn_{\ell=0}^{p_2}y^{-(j+\ell)}(j)_{\nu-\mu}(\ell)_{\mu}
a_{j}(0)b_{\ell}(0).
\end{align}
When $\nu>0$ and $k_1+k_2>0$, we have $[f_1,f_2]_{\nu}(\tau)=O(y^{-\rho})$ as $\tau\to i\infty$ for some $\rho>0$.Moreover, for $t>0$, we set
\begin{align}
a(t,y)&:=\sumn_{n+m=t}\Bigg(\sumn_{\mu=0}^{\nu}((k_2,k_2))_{\nu,\mu}\sumn_{j=0}^{p_1}\sumn_{\ell=0}^{p_2}\sumn_{s=0}^{\nu}\frac{y^{-(j+\ell+s)}}{(4\pi)^s}\mathfrak{c}_{s,\nu,\mu}(j,\ell,m,n)\Bigg) a_{j}(n)b_{\ell}(m).\label{tth-coef-bracket}
\end{align}
We recall that the depths $p_1\leq\frac{k_1}{2}$ and $p_2\leq \frac{k_2}{2}$.Note the inequality
\begin{align}
k_1+k_2+2\nu-2-s-j-\ell& \geq k_1+k_2-j-\ell 
\geq k_1+k_2-p_1-p_2  \geq\frac{k_1}{2}+\frac{k_2}{2}>0.
\end{align}
Using this and \eqref{tth-coef-bracket}, we have $a(t,y)=O(y^{2-(k_1+k_2+2\nu)})$ as $y\to 0$. Therefore, $[f_1,f_2]_{\nu}(\tau)$ is of weight $k_1+k_2+2\nu\geq 2$ that satisfies conditions $(1)$ and $(2)$ of the holomorphic projection and we have the claim by writing $\Gamma(s)$ and the Mellin transform of $e^{-4\pi ny}$ and using \cite[Proposition 3.2]{mertens2016special}. When $\nu=0$, using \eqref{constant-bracket}, we have $[f_1,f_2]_{\nu}(\tau)-a_{0}(0)b_{0}(0)=O(y^{-\rho})$ as $\tau\to i\infty$ for some $\rho>0$ and the proof follows as in the case of $\nu>0$.
\end{proof}
Define the funtion
\begin{equation}\label{phi-n-reg}
\phi_n(\kappa,T;r) :=
\begin{cases}
\dfrac{\Gamma(\kappa,rnT)}{(rn)^\kappa},
& n \ne 0, \\[6pt]
-\dfrac{T^\kappa}{\kappa},
& n = 0 \text{ and } \kappa \ne 0, \\[6pt]
-\log T,
& n = 0 \text{ and } \kappa = 0,
\end{cases}
\end{equation}
used in the definition of trace in \eqref{square-trace-non-twist}.
We now state and prove a twisted analogue of \cite[Theorem 1.2]{Li-Zemel}, taking a remark in their paper as our starting point. Working with the lattice $L_\Delta$, we adapt the arguments of \cite[Theorem 1.1]{Li-Zemel} and \cite[Corollary 4.4]{Li-Zemel}. The proof draws directly on Li and Zemel’s theta lift construction and makes substantial use of the specialized notation and terminology of \cite{Li-Zemel}, neither of which is needed elsewhere for our main results. We therefore give an outline of the proof in the Appendix~\ref{appendix2} so that the main exposition remains streamlined and self-contained.

\begin{proposition}\label{Li-Zemel-twisted-thm}
 Let $\Delta<0$ be a fundamental discriminant and $k\geq 1$ be odd.     Moreover, assume $f\in {M}_{2k}^{!,\leq p}$ with $p<k$. Then ${\mathcal{S}}_{\Delta,k}(f)\in  {M}_{k+\frac{1}{2}}^{\leq \lfloor\frac{p}{2}\rfloor}(\Gamma_{0}(4)) $ satisfy Kohnen's plus space condition with the Fourier expansion given by
 \begin{align}
{\mathcal{S}}_{\Delta,k}(f)=\sumn_{j=0}^{\lfloor\frac{p}{2}\rfloor}\frac{|\Delta|^j}{(16\pi v)^jj!}\left((2j)!a_{2j}(0)L(1-k+2j,\chi_\Delta)+\sumn_{d>0}{\rm Tr}_{\Delta,d}({\bf L}^{2j}f)q^d \right)   \end{align}
\end{proposition}

\subsection{Analytic Properties of shifted convolution series}
 Recall the shifted convolution series defined in \eqref{shifted-series} and $K=k_1+2-k_2$ defined in \eqref{K-def}. Our next claim establishes the analytic properties of $D_K(f,g,N,s)$.
 
\begin{proposition}\label{shifted-region-prop}
For fixed $N\geq 1$,   $D_K(f,g,N,s)$ is holomorphic in ${\rm Re}(s)>k_2-\frac{K}{2}-\delta$ for some $\delta>0$.
\end{proposition}
\begin{proof}
 Fix $\mathcal{K}\subset \mathbb{C}$ be a compact set and $\sigma_0:=\inf_{s\in \mathcal{K}}{\rm Re}(s)$. We claim that 
\begin{align}\label{W-j-boun}
 W_{K,j}(N,m,s)\ll_{\mathcal{K},j,N}m^{-K+1+j-\sigma_{0}}\quad \quad (s\in \mathcal{K}) \end{align}
for $0\leq j\leq p$ and $j\leq K-2$. Set $z=N/(N+m)$. Recall the Taylor expansion 
$ \displaystyle \sumn_{t\geq 0}\frac{(s)_t}{t!}z^t=(1-z)^{-s}$,    
which holds for $|z|<1$, uniformly for $s\in \mathcal{K}$. Using \eqref{eq:Wj-neq2} then results in 
\begin{align}
 \frac{(K-2)!}{N^t(K-2-t)!}W_{K,j}(N,m;s)&=m^{-s}\left(1-\sumn_{t=0}^{K-2-j}\frac{(s)_t}{t!}\frac{N^t}{(N+m)^{t}}\left(\frac{m}{N+m}\right)^s\right)\\
&= m^{-s}(1-z)^{s}\left((1-z)^{-s}-\sumn_{t=0}^{K-2-j}\frac{(s)_t}{t!}z^t\right)
 =m^{-s}(1-z)^{s}R_{j}(s,z),\label{W-j-R-j-exp}
\end{align}
where $R_{j}(s,z):=\sumn_{t=K-1-j}^{\infty}\tfrac{(s)_t}{t!}z^t$. Note that for $m\geq 2N$, we have $0<z\leq 1/3$. As $\mathcal{K}\times \{z\in \mathbb{C}:|z|=1/2\}$ is compact and $(s,z)\mapsto (1-z)^{-s}$ is jointly continuous on it, the number $\mathbf{A}_\mathcal{K}:=\sup_{\substack{s\in \mathcal{K}}\\|z|=\frac 12}|(1-z)^{-s}|<\infty$. By Cauchy's coefficient estimate, we get $|(s)_t/t!|\leq \mathbf{A}_\mathcal{K}2^t $. Using this, we have for $|z|\leq 1/3$ 
\begin{align}
|R_{j}(s,z)|\leq \mathbf{A}_\mathcal{K}  \sumn_{t=K-1-j}^{\infty}(2|z|)^{t}=  \mathbf{A}_\mathcal{K}\frac{(2|z|)^{K-1-j}}{1-2|z|}\leq  3\mathbf{A}_\mathcal{K}2^{K-1-j}|z|^{K-1-j}\ll_{\mathcal{K},j}|z|^{K-1-j}.\label{R-j-bound}
\end{align}
Moreover, since $2/3\leq 1-|z|\leq 1$, compactness also gives $|(1-z)^s|\leq C_\mathcal{K}$ for some constant $C_\mathcal{K}>0$. Using this, \eqref{R-j-bound}, and \eqref{W-j-R-j-exp}, we get the Claim in \eqref{W-j-boun}.

Next, using \eqref{shifted-series} and \eqref{a-mass-coeff}, we have 
\begin{align}
D_K(f,g,N,s)&=\sumn_{j=0}^p \frac{N^j}{(K-2)_j}\sumn_{m=1}^{\infty}a_{j}(N+m)\bar{b}(m)W_{K,j}(N,m;s)\\   
&=\sumn_{j=0}^p \frac{N^j}{(K-2)_j}\sumn_{m=1}^{\infty}\left((-1)^j\sumn_{\ell=j}^{p}\binom \ell j(k-\ell-j)_j(N+m)^{\ell-j}c_\ell(N+m)\right)\bar{b}(m)W_{K,j}(N,m;s)\\
&=\sumn_{\ell=0}^{p}\sumn_{m=1}^\infty c_\ell(N+m)\bar{b}({m}){\sumn_{j=0}^\ell(-1)^j\binom \ell j(k-\ell-j)_j\frac{N^j(N+m)^{\ell-j}}{(K-2)_j}W_{K,j}(N,m;s)}.\label{D-f-g-in-K-l}
\end{align}
For notational convenience, we set
\begin{align}\label{K-l-def}
  U_{K,\ell}(N,m;s):=  \sumn_{j=0}^\ell(-1)^j\binom \ell j(k-\ell-j)_j\frac{N^j(N+m)^{\ell-j}}{(K-2)_j}W_{K,j}(N,m;s)
\end{align}
From \cite{har03} or \cite{Blomer2004} (see also \cite[Page 63]{mertens2016special}), for two different cusp forms of weights $k_1,k_2$ with coefficients $a_1(n),a_{2}(n)$, we have  
\begin{align}\label{blomer-shifted}
\sumn_{m\leq M}a_1({m+h})\bar{a}_{2}(m)\ll_\epsilon M^{\frac{k_1+k_2}{2}-\delta}   
\end{align}
for $h\leq M^{\frac{4}{3}-\epsilon}$ and $\delta>0$. We wish to see the saving in \eqref{D-f-g-in-K-l} when multiplied by $U_{K,\ell}(N,m;s)$. Note that using \eqref{W-j-boun}, we get for $m\geq 2N$
\begin{align}\label{K-l-vound}
U_{K,\ell}(N,m;s)\ll_{N,\mathcal{K},\ell}m^{\ell-K+1-\sigma_0}.   \end{align}
Fix $0\leq\ell\leq p$ and $N\geq 1$. Using Abel summation formula, we get 
\begin{align}
& \sumn_{M\leq m\leq2M} c_\ell(N+m)\bar{b}({m})
U_{K,\ell}(N,m;s)=\sumn_{1\leq m \leq 2M}   c_\ell(N+m)\bar{b}({m})  U_{K,\ell}(N,2M;s)\\
&-\sumn_{1\leq m \leq M}   c_\ell(N+m)\bar{b}({m})  U_{K,\ell}(N,M;s)-\int\nolimits_{M}^{2M}\left(\sumn_{1\leq m \leq t}   c_\ell(N+m)\bar{b}({m})\right)\partial_tU_{K,\ell}(N,t;s)dt.\label{abel-shifted-twist}
\end{align}
The first two terms in \eqref{abel-shifted-twist} can be bounded using \eqref{blomer-shifted} and \eqref{K-l-vound}, and we have 
\begin{align}\label{first-2-abel}
\hspace{-1cm}\sumn_{1\leq m \leq 2M}   c_\ell(N+m)\bar{b}({m})  U_{K,\ell}(N,2M;s),\sumn_{1\leq m \leq M}   c_\ell(N+m)\bar{b}({m})  U_{K,\ell}(N,M;s)\ll_{N,\mathcal{K},\ell} M^{\theta_\ell+\ell-K+1-\sigma_0},    
\end{align}
where  $\theta_\ell:=\frac{k_1-2\ell+k_2}{2}-\delta_{\ell}$ for some $\delta_{\ell}>0$. 
The bound on the integral in \eqref{abel-shifted-twist} is given in Lemma~\ref{abel-lemma}, whose statement and proof are given after the proof of this Proposition.

Thus using Lemma~\ref{abel-lemma} and \eqref{blomer-shifted}, we have
\begin{align}
\int\nolimits_{M}^{2M}\Big(\sumn_{1\leq m \leq t}   c_\ell(N+m)\bar{b}({m})\Big)\frac{\partial}{\partial t}U_{K,\ell}(N,t;s)dt\ll_{N,\mathcal{K},\ell} M^{\theta_\ell+\ell-K+1-\sigma_0}.\label{int-bound-shift}
\end{align}
Finally, using \eqref{first-2-abel} and \eqref{int-bound-shift} into \eqref{abel-shifted-twist}, we get
\begin{align}\label{l-block-bound}
& \sup_{s\in \mathcal{K}}\left|\sumn_{M\leq m\leq2M} c_\ell(N+m)\bar{b}({m})
U_{K,\ell}(N,m;s)\right|\ll_{N,\ell}M^{\theta_\ell+\ell-K+1-\sigma_0}=M^{k_2-\frac{K}{2}-\delta_\ell-\sigma_0}.
\end{align}

Choose $\delta=\min_{0\leq \ell\leq p}\delta_{_\ell}$. Therefore, using \eqref{D-f-g-in-K-l}, \eqref{K-l-def},  and \eqref{l-block-bound}, we get 

\begin{align}
& \sup_{s\in \mathcal{K}}\left|\sumn_{\ell=0}^{p}\sumn_{M\leq m\leq2M} c_\ell(N+m)\bar{b}({m})
U_{K,\ell}(N,m;s)\right|\ll_{N}M^{k_2-\frac{K}{2}-\delta-\sigma_0}.
\end{align}
   
If $\mathcal{K}$ lies within the half-plane specified in the claim, then $\sigma_0>k_2-\frac{K}{2}-\delta$. Taking $M=2^\ell$ establishes that the geometric series converges on dyadic blocks once they are sufficiently large. The remaining finitely many terms with $m<2N$ define functions that are entire and bounded on $\mathcal{K}$. The Weierstrass test then yields the desired conclusion for $K>\max\{2,p+1\}$.

The argument for $K=2$ and $p=1$ is slightly different. Note that in this case, using \eqref{shifted-series}, we have 
\begin{align}
D_2(f,g,N,s):=\sumn_{m=1}^{\infty}a_{0}(N+m)\bar{b}(m)W_{2,0}(N,m;s)+   \sumn_{m=1}^{\infty}a_{1}(N+m)\bar{b}(m)W_{2,1}(N,m;s)  .
\end{align}
By similar argument shown above, we can show that the first term is holomorphic when ${\rm Re}(s)>k_2-1-\delta$. To study the second sum, first we note that 
\begin{align}
    &\mathcal{J}_N(t):=\left[\log\left(1+\frac{t}{N}\right)-\sumn_{\ell=1}^{k_2-2}\frac{1}{\ell}\left(\frac{t}{N+t}\right)^{\ell}\right]\ll_N \log(2t),
    \quad\mathcal{J}_N'(t)\ll_N t^{-1}.
\end{align}
this leads to the bounds
\begin{align}
&|t^{-s}\mathcal{J}_N(t)|\ll_{\mathcal{K},N} t^{-\sigma_0}\log(2t),\quad 
\left|\frac{d}{dt}(t^{-s}\mathcal{J}_N(t))\right|\ll_{\mathcal{K},N} t^{-\sigma_0-1}\log(2t).
\end{align}
Using Abel summation, this leads to 
\begin{align}
 \left|\sumn_{M\leq m\leq  2M}a_{1}(N+m)\bar{b}(m)W_{2,1}(N,m;s)   \right| \ll_{\mathcal{K},N}M^{k_2-1-\delta-\sigma_0}\log(2M).
\end{align}
By the similar argument as above, this proves the claim.
\end{proof}

\begin{lem} \label{abel-lemma}
 Keep the notation as in Proposition~\ref{shifted-region-prop}. We have 
    \begin{align}\label{der-K-l-claim}
\frac{\partial}{\partial t}U_{K,\ell}(N,t;s)\ll_{N,\mathcal{K},\ell}t^{\ell-K-\sigma_0}.
\end{align}
\end{lem}
\begin{proof}
In order to estimate the above, from \eqref{K-l-def}, it is clear that we need to estimate \begin{align}\label{der-w-in-K}
\frac{\partial}{\partial t}(N+t)^{\ell-j}W_{K,j}(N,t;s)=(\ell-j)(N+t)^{\ell-j-1}W_{K,j}(N,t;s)+(N+t)^{\ell-j}\frac{\partial}{\partial t}W_{K,j}(N,t;s).
\end{align}
Using \eqref{W-j-boun}, the first term  satisfies
\begin{align}\label{first-der-w-in-K}
(\ell-j)(N+t)^{\ell-j-1}W_{K,j}(N,t;s)\ll_{N,\mathcal{K},\ell}t^{\ell-K-\sigma_0}.    
\end{align}
Moreover, it follows from \eqref{W-j-R-j-exp} using $z=\tfrac{N}{N+t}$ that 
\begin{align}
&\frac{\partial}{\partial t}W_{K,j}(N,t;s)
=-(N+t)^{-s-1}\left(sR_j(s,z)+z\frac{\partial}{\partial z}R_j(s,z)\right).\label{der-W-j}
\end{align}
By \eqref{R-j-bound}, $R_j(s,z)\ll_{\mathcal{K},j}|z|^{K-1-j}$. A similar computation for \eqref{R-j-bound} results in $\frac{\partial}{\partial z}R_j(s,z)\ll_{\mathcal{K},j}|z|^{K-2-j}$. Using this into \eqref{der-W-j}, we obtain $(N+t)^{\ell-j} \ \frac{\partial}{\partial t}W_{K,j}(N,t;s)\ll_{\mathcal{K},j,N} (N+t)^{\ell-j} \   t^{-\sigma_0-K+j} \ll t^{\ell-\sigma_0-K}.$ This bound along with \eqref{first-der-w-in-K} proves \eqref{der-K-l-claim}.  
\end{proof}
Before proving Theorem \ref{main-shifted-thm}, we recall assumptions in the theorem and notations involved. Suppose that $f\in  {S}_{k_1}^{\leq p}(r)$. It is known that $f$ admits the Maass--Shimura decomposition \cite[lemma~8.2]{Shimura1987} (see also \cite[Theorem~5.2]{Shimura2012})
\begin{equation}\label{eq:MSdecomp}
f(\tau)=\sumn_{\ell=0}^{p}R_{k-2\ell}^{(\ell)}h_\ell(\tau),\qquad h_\ell\in S_{k_1-2\ell},\qquad k_1-2\ell>0,
\end{equation}
where 
\begin{align}\label{raising-def}
R_w=\mathbf{D}-w/(4\pi y), \ \tau=x+iy, \text{ and } R_w^{(r)}=R_{w+2r-2}\circ\cdots\circ R_w. 
\end{align}
Write
\begin{equation}\label{eq:Ffourier}
f(\tau)=\sumn_{j=0}^{p}\frac{f_j(\tau)}{(4\pi y)^j},\qquad f_j(\tau)=\sumn_{n=1}^{\infty}a_j(n)q^n.
\end{equation}
The functions $f_j$ need not be modular. Using \cite[p.~51, Eq.~(56)]{Zagier2008}  gives  $$R_{k-2r}^{(r)}h_r=\sumn_{j=0}^{r}(-1)^j\binom rj(k-r-j)_j(4\pi y)^{-j}D^{r-j}h_r.$$
Writing $h_r(\tau)=\sumn_{n\ge1}c_r(n)q^n$ and using this, \eqref{eq:MSdecomp}, and \eqref{eq:Ffourier} results in 
\begin{align}
\sumn_{j=0}^{p}\frac{\sumn_{n=1}^{\infty}a_j(n)q^n}{(4\pi y)^j}   = \sumn_{r=0}^{p}\sumn_{j=0}^{r}(-1)^j\binom rj(k-r-j)_j(4\pi y)^{-j}\sumn_{n=1}^{\infty}n^{r-j}c_\ell(n)q^n.
\end{align}
Comparing the coefficients of $y^{-j}$ followed by that of $q^n$ gives,
\begin{align}\label{a-mass-coeff}
a_{j}(n)=(-1)^j\sumn_{\ell=j}^{p}\binom \ell j(k-\ell-j)_jn^{\ell-j}c_\ell(n).
\end{align}
For even $k_2>0$, let $g\in S_{k_2}(r)$. Then there exists $M_{g}\in H_{2-k_2}(r)$ whose shadow is $g$ (see \cite{BruinierFunke2004}). Thus, we have
\begin{equation}\label{eq:shadow}
\xi_{2-k_2} M_g=g\in S_{k_2},\qquad g(\tau)=\sumn_{m=1}^{\infty}b(m)q^m.
\end{equation}
The Fourier expansion of $M_g$ is given by \cite[Eq. (1.2), (1.3)]{BruinierOnoRhoades2008}, where
\begin{align}\label{pre-xi-g}
 M_g^+(\tau):=\sumn_{m\gg-\infty}u(m)q^m,\,M_g^{-}(\tau) :=-\frac{1}{(4\pi)^{k_2-1}}\sumn_{m=1}^{\infty}  \frac{\bar{b}(m)}{m^{k_2-1}}\Gamma(k_2-1,4\pi m y)q^{-m}.
\end{align}
We denote the $N$-th Fourier coefficient of  $f_jM_{g}^{+}$ for $0\leq j\leq p$ by
\begin{align}\label{hol-part-proj}
  U_{j}(N)=\sumn_{\substack{n\geq 1,t\geq t_0\\n+t=N}}a_{j}(n)u(t)  .
\end{align}
We also need the following bound for the shifted convolution of coefficients $a_j(n)$ and $b(n)$ to prove Theorem \ref{main-shifted-thm}. 
 \begin{lem}\label{shifted-aj-b-bound}
 Let $a_j(n)$ and $b(n)$  be the Fourier coefficients defined in \eqref{eq:Ffourier} and \eqref{eq:shadow}, respectively. There exists $\delta>0$, such that
\begin{align}
 \sumn_{m\leq X}{a_{j}(m+N)\bar{b}(m)}\ll_N    X^{\frac{k_1+k_2}{2}-j-\delta}.
\end{align}
 \end{lem}
 \begin{proof}
Using \eqref{a-mass-coeff}, we have 
\begin{align}
 \sumn_{m\leq X}{a_{j}(m+N)\bar{b}(m)} = (-1)^j\sumn_{\ell=j}^{p}\binom \ell j(k-\ell-j)_j\sumn_{m\leq X}{(m+N)^{\ell-j}c_\ell(m+N)\bar{b}(m)}.
\end{align}
Next, using \eqref{blomer-shifted}, we have $\sumn_{m\leq X}{c_\ell(m+N)\bar{b}(m)} \ll_NX^{\frac{k_1-2\ell+k_2}{2}-\delta}$. Using this and the Abel summation proves the claim when we sum over $\ell$.
 \end{proof}
 We are now ready to prove Theorem \ref{main-shifted-thm}.
\section{Proof of Theorem \ref{main-shifted-thm}}\label{shifted-proof0-sec}\label{section-pf-1}
The proof is done by projecting the form $fM_g$ holomorphically of weight $K:=k_1+2-k_2$. Using \eqref{eq:Ffourier} and \eqref{pre-xi-g}, we have 
 \begin{align}
&fM_g=\sumn_{j=0}^{p}\frac{1}{(4\pi y)^j}\sumn_{N\gg-\infty}\sumn_{n+m=N}a_{j}(n)u(m)q^N\\
  &\hspace{1cm}-\frac{1}{(4\pi)^{k_2-1}}\sumn_{j=0}^{p}\frac{1}{(4\pi y)^j}\sumn_{N\in \Z}\sumn_{m=1}^{\infty}\frac{a_{j}(m+N)\bar{b}(m)}{m^{k_2-1}}\Gamma(k_2-1,4\pi my)q^{N}=:\sumn_{N\in \Z}a_{fM_g}(N,y)q^N.\label{fH-exp}
 \end{align}
Recall the assumption that either $K>\max\{2,p+1\}$ or that $K=2$ and $p=1$.  We treat both cases separately.

\subsubsection{The case $K>\max\{2,p+1\}$}

We first write down an incomplete Gamma integral which appears while computing the holomorphic projection (see proof of \cite[Proposition 3.5]{mertens2016special} to compute this integral). 
\begin{lem}\label{B-r-a-lem}
For $0<r\in\Z, a>0,x>0 $, let 
\begin{align}\label{b-r-a-def}
 B_{r,a}(x):=\frac{x^r}{\Gamma(r)}\int_{0}^{\infty}v^{r-1}e^{-xv}\Gamma(a,v)dv.   
\end{align}
Then we have the relation \quad $ 
\tfrac{N^j\Gamma(K-1-j)}{\Gamma(K-1)}{B_{K-1-j,k_2-1}(N/m)}/{m^{k_2-1}}=\Gamma(k_2-1)W_{j}(N,m;k_2-1)$. 
\end{lem}

Note that $K-2-j\geq0$ under the assumption $K>{\rm max}\{2,p+1\}$. {Therefore, using the definition of holomorphic projection from \eqref{proj-coeff-form} for $N\geq1$, the contribution of the integral from the first term in \eqref{fH-exp} comes from}
 \begin{align}
 \frac{(4\pi N)^{K-1}}{\Gamma(K-1)}\int_{0}^{\infty}(4\pi y)^{-j}e^{-4\pi N y}y^{K-2}dy=N^{j}\frac{(K-2-j)!}{(K-2)!}   , 
 \end{align}
 which gives \begin{align}\label{first-term-cont-main}
     \sumn_{j=0}^{\min \{p,K-2\}}    \frac{N^j(K-2-j)!}{(K-2)!}U_{j}(N)
 \end{align} using \eqref{hol-part-proj}. Next, computing the projection of the second term in \eqref{fH-exp} requires showing that the sum over $m$ can be interchanged with the integral. This interchange must be justified carefully because convergence near $y=0$ is delicate when that term is inserted into the projection integral \eqref{proj-coeff-form}. For each $j$, it suffices to justify the interchange. Using partial summation and Lemma \ref{shifted-aj-b-bound}, we can write 
 \begin{align}\label{shifted-gamma-eq}
 \sumn_{m\leq X}\frac{a_j(m+N)\bar{b}(m)}{m^{k_2-1}} \ll_{N,j}X^{\frac{K}{2}-j-\delta}-\int_{1}^Xt^{\frac{K}{2}-j-\delta-1}dt\ll_{N,j}X^{\max\{\frac{K}{2}-j-\delta,0\}}
 \end{align}
 Next, using the integral representation of the incomplete gamma function and \eqref{shifted-gamma-eq}, we may write the partial sum
 \begin{align}\label{shifted-gamma-bound}
\frac{1}{(4\pi y)^j}\sumn_{m=1}^{\ell}\frac{a_{j}(m+N)\bar{b}(m)}{m^{k_2-1}}\Gamma(k_2-1,4\pi my)&=(4\pi y)^{k_2-1-j}\sumn_{m=1}^{\ell}\frac{a_{j}(m+N)\bar{b}(m)}{m^{k_2-1}}\int_{m}^{\infty}t^{k_2-1}e^{-4\pi y t}dt\\
&\ll_{N,j}y^{-\max\{j,\frac{K}{2}-\delta\}}
 \end{align}
 uniformly in $\ell$. Using this, it is enough to check that $e^{-4\pi Ny}y^{K-2-\max\{j,\frac{K}{2}-\delta\}}$ is integrable near zero. However, the assumption on $K$ in the theorem ensures this. This justifies the interchange. Therefore, using \eqref{proj-coeff-form} for $N\geq1$, the contribution of the integral from the second term in \eqref{fH-exp} comes from 
 \begin{align}\label{fH-int}
  \frac{(4\pi N)^{K-1}}{\Gamma(K-1)}   \int_{0}^{\infty}(4\pi y)^{-j}\Gamma(k_2-1,4\pi my)e^{-4\pi Ny}y^{K-2} dy={N^j}\frac{\Gamma(K-1-j)}{\Gamma(K-1)}B_{K-1-j,k_2-1}(N/m),
 \end{align}
 where we use \eqref{b-r-a-def}. Using this, Lemma \ref{B-r-a-lem} and \eqref{shifted-series}, the contribution of the second term in \eqref{fH-exp} is
 \begin{align}
&\frac{-1}{(4\pi)^{k_2-1}}\sumn_{j=0}^{p}\sumn_{m=1}^{\infty} \frac{a_{j}(N+m)\bar{b}(m)}{m^{k_2-1}}  \frac{N^j\Gamma(K-1-j)}{\Gamma(K-1)}B_{K-1-j,k_2-1}\Big(\frac N m\Big)=-\frac{\Gamma(k_2-1)}{(4\pi)^{k_2-1}}D_{K}(f,g,N,k_2-1).
 \end{align}
Adding the above and \eqref{first-term-cont-main} gives $c(N)$ in Theorem \ref{main-shifted-thm}. The modularity follows from Proposition \ref{proj-prop}.

\subsubsection{The case $K=2$ and $p=1$}\label{proof-k2p1} Note that in this case $k_1=k_2$. Using \eqref{eq:MSdecomp} and \eqref{eq:Ffourier}, we have $ f=f_0+\frac{f_1}{4\pi y}=h_0+R_{k_1-2}h_1.$ Expressing $f$ in this form and using \eqref{eq:Ffourier} to compare the Fourier expansions of both sides, we obtain 
\begin{align}
fM_g=h_0M_g+\mathbf{D}h_1 \,M_g   -\frac{k_1-2}{4\pi y}h_1M_g,\label{fH-first-exp}\\
 a_{0}(n)= c_0(n)+nc_{1}(n),\quad a_1(n)=-(k_1-2)c_1(n),\label{maass-usual-comp}
\end{align}
where we write the Fourier expansion $h_{0}(\tau)=\sumn_{n\geq 1}c_0(n)q^n,\,h_{1}(\tau)=\sumn_{n\geq 1}c_1(n)q^n$.  Using \eqref{fH-first-exp}, 
decomposing further $M_g$ into its holomorphic and non-holomorphic part using \eqref{pre-xi-g} results in $fM_g=(h_0+\mathbf{D}h_1)M_g^+  +(h_0+\mathbf{D}h_1)M_g^{-}-\frac{k_1-2}{4\pi y}(h_1M_g^++h_1M_g^-)$. Therefore, we write using this and \eqref{pre-xi-g} that 
\begin{align}
&fH=(h_0+\mathbf{D}h_1)M_g^+  -\frac{(k_2-2)!}{(4\pi)^{k_2-1}}\sumn_{N\in \Z}\left(\sumn_{m=1}^{\infty}  \frac{(c_0(N+m)+(N+m)c_1(N+m))\bar{b}(m)}{m^{k_2-1}}\frac{\Gamma(k_2-1,4\pi m y)}{(k_2-2)!}\right)q^N\\
&-\frac{k_1-2}{4\pi y}\left(h_1M_g^+-\frac{(k_2-2)!}{(4\pi)^{k_2-1}}\sumn_{N\in \Z}\left(\sumn_{m=1}^{\infty}  \frac{c_1(N+m)\bar{b}(m)}{m^{k_2-1}}\frac{\Gamma(k_2-1,4\pi m y)}{(k_2-2)!}\right)q^N\right).\label{fH-expr}\\
\end{align}
Define  $V(N)$ and $U_{0}(N)$ such that
\[h_1M_g^{+}(\tau)=\sumn_{N\in \Z}V(N)q^N \quad \text{ and } \quad (h_0+\mathbf{D}h_1)M_g^+(\tau)=\sumn_{N\in \Z}U_{0}(N)q^N. \]
Therefore, it follows from \eqref{fH-exp} and \eqref{fH-expr} that 
\begin{align}
&a_{fM_g}(N,y)=U_0(N)- \frac{(k_2-2)!}{(4\pi)^{k_2-1}}\sumn_{m=1}^{\infty}  \frac{(c_0(N+m)+(N+m)c_1(N+m))\bar{b}(m)}{m^{k_2-1}}\frac{\Gamma(k_2-1,4\pi m y)}{(k_2-2)!}\\
&-\frac{k_1-2}{4\pi y}\left(V(N)-\frac{(k_2-2)!}{(4\pi)^{k_2-1}}\sumn_{m=1}^{\infty}  \frac{c_1(N+m)\bar{b}(m)}{m^{k_2-1}}+\frac{(k_2-2)!}{(4\pi)^{k_2-1}}\sumn_{m=1}^{\infty}  \frac{c_1(N+m)\bar{b}(m)}{m^{k_2-1}}\left(1-\frac{\Gamma(k_2-1,4\pi m y)}{(k_2-2)!}\right)\right),\label{a-fh-des}
\end{align} 
where, within the parentheses multiplied by $(k_1-2)/4\pi y$ in \eqref{fH-expr}, we add and subtract the same term, $\frac{(k_2-2)!}{(4\pi)^{k_2-1}}\sumn_{m=1}^{\infty} \frac{c_1(N+m)\bar{b}(m)}{m^{k_2-1}}$. Next, to estimate $a_{fM_g}(N,y)$ near zero, using the Abel summation and \eqref{blomer-shifted}, the following bound holds 
\begin{align}
\sumn_{m\leq M}  \frac{(c_0(N+m)+(N+m)c_1(N+m))\bar{b}(m)}{m^{k_2-1}}\frac{\Gamma(k_2-1,4\pi m y)}{(k_2-2)!}\ll_Ny^{-1+\delta},\label{hH-est}\\
\sumn_{m\leq M}  \frac{c_1(N+m)\bar{b}(m)}{m^{k_2-1}}\left(1-\frac{\Gamma(k_2-1,4\pi m y)}{(k_2-2)!}\right)\ll_{N}y^{\delta}\label{h-0+Dh1-est}
\end{align}
for $0<y\leq 1$ and uniformly in $M$. Using \eqref{hH-est} and \eqref{h-0+Dh1-est} in \eqref{a-fh-des}, we get 
\begin{align}\label{fH-cpeff-growth}
a_{fM_g}(N,y)= -\frac{k_1-2}{4\pi y}\left(V_N-\frac{(k_2-2)!}{(4\pi)^{k_2-1}}\sumn_{m=1}^{\infty}  \frac{c_1(N+m)\bar{b}(m)}{m^{k_2-1}}\right)+O_{N}(y^{-1+\delta}).   
\end{align}
Next, using the decay of $fM_g$ at cusps, we show that $$X_N:=V_N-\frac{(k_2-2)!}{(4\pi)^{k_2-1}}\sumn_{m=1}^{\infty}  \frac{c_1(N+m)\bar{b}(m)}{m^{k_2-1}}=0.$$ 
To see this, note that using Theorem \ref{decay-lemma}, we have 
\begin{align}\label{proj-fH-coeff-def}
 a_{fM_g}(N):=\lim_{s\to 0}   4\pi N \int_0^{\infty} a_{fM_g}(N, y) \, e^{-4\pi N y} \, y^{-s} \, dy
\end{align}
exists. However, substituting \eqref{fH-cpeff-growth} along with $e^{-4\pi Ny}=1+O_{N}(y)$ into the integral in \eqref{proj-fH-coeff-def} yields for small $\epsilon>0$
\begin{align}
&4\pi N\int_0^{\infty} a_{fM_g}(N, y) \, e^{-4\pi N y} \, y^{-s} \, dy\\
&=4\pi N\int_{0}^{\epsilon} \left(-\frac{k_1-2}{4\pi y}X_N+O_N(y^{-1+\delta})\right)y^{-s}dy+4\pi N\int_\epsilon^{\infty} a_{fM_g}(N, y) \, e^{-4\pi N y} \, y^{-s} \, dy. \label{int-identity-proj}
\end{align}
After carrying out the integration, the leading term containing $X_N$ above becomes $NX_N\frac{\epsilon^{-s}}{s}$. Its limit as $s\to 0$ fails to exist, whereas the remaining integrals in \eqref{int-identity-proj} do have limits. Hence, by \eqref{proj-fH-coeff-def}, one must conclude that $X_N=0$. Using this into \eqref{a-fh-des} results in 
\begin{align}
&a_{fM_g}(N,y)=U_N- \frac{(k_2-2)!}{(4\pi)^{k_2-1}}\sumn_{m=1}^{\infty}  \frac{(c_0(N+m)+(N+m)c_1(N+m))\bar{b}(m)}{m^{k_2-1}}\frac{\Gamma(k_2-1,4\pi m y)}{(k_2-2)!}\\
&\hspace{3cm}-\frac{k_1-2}{4\pi y}\left(\frac{(k_2-2)!}{(4\pi)^{k_2-1}}\sumn_{m=1}^{\infty}  \frac{c_1(N+m)\bar{b}(m)}{m^{k_2-1}}\left(1-\frac{\Gamma(k_2-1,4\pi m y)}{(k_2-2)!}\right)\right).\label{a-fh-sim}
\end{align} 
Therefore, using \eqref{a-fh-sim} and the dominated convergence theorem, we remove the limit in $s$ from \eqref{proj-fH-coeff-def} and its enough to compute \eqref{proj-fH-coeff-def} without the $s$ limit. Finally, using (see \cite[Proposition 3.5]{mertens2016special} proof for the first integral)
\begin{align}
 & 4\pi N\int_{0}^{\infty}  \tfrac{\Gamma(k_2-1,4\pi m y)}{(k_2-2)!}e^{-4\pi N y}dy=1-\left(\tfrac{m}{m+N}\right)^{k_2-1}, \int_{0}^{\infty}\tfrac{1-\frac{\Gamma(k_2-1,4\pi m y)}{(k_2-2)!}}{y}e^{-4\pi N y}dy=\log\left(1+\tfrac{m}{N}\right)-\sumn_{r=1}^{k_2-2}\tfrac{(\frac{m}{N+m})^r}{r},
\end{align}
and \eqref{a-fh-sim} into \eqref{proj-fH-coeff-def} results in 
\begin{align}
 a_{fM_g}(N)&=\sumn_{\substack{n\geq1,t\geq t_0\\n+t=N}}(c_0(n)+nc_1(n))u(t)-\frac{(k_2-2)!}{(4\pi)^{k_2-1}} \sumn_{m\geq 1}\frac{\bar{b}(m)}{m^{k_2-1}}\bigg[c_0(N+m)\left(1-\left(\frac{m}{N+m}\right)^{k_2-1}\right)\\
 &\hspace{-1cm}+c_1(N+m)\Big((N+m)\left(1-\left(\frac{m}{N+m}\right)^{k_2-1}\right)+(k_2-2)N\Big(\log\left(1+\frac{m}{N}\right)-\sumn_{\ell=1}^{k_2-2}\frac{1}{\ell}\left(\frac{m}{N+m}\right)^{\ell}\Big)\Big)\bigg].\label{projected-2}
\end{align}
From \eqref{eq:Wj-neq2} and \eqref{eq:Wj-eq2}, using
\begin{align}
&\left(1-\left(\frac{m}{N+m}\right)^{k_2-1}\right)=W_{2,0}(N,m;k_2-1) ,-\frac{N}{m^{k_2-1}}\left[\log\left(1+\frac{m}{N}\right)-\sumn_{\ell=1}^{k_2-2}\frac{1}{\ell}\left(\frac{m}{N+m}\right)^{\ell}\right]=W_{2,1}(N,m;k_2-1,),
\end{align}
into \eqref{projected-2} implies that $a_{fM_g}(N)$ equals
\begin{align}
 &\sumn_{\substack{n\geq1,t\geq t_0\\n+t=N}}(c_0(n)+nc_1(n))u(t)-\frac{(k_2-2)!}{(4\pi)^{k_2-1}} \sumn_{m\geq 1}\frac{\bar{b}(m)(c_{0}(N+m)+(N+m)c_1(N+m))}{m^{k_2-1}}W_{2,0}(N,m;k_2-1)\\
 &-\frac{(k_2-2)!}{(4\pi)^{k_2-1}} \sumn_{m\geq 1}{\bar{b}(m)(2-k_2)c_1(N+m)}W_{2,1}(N,m;k_2-1).   
\end{align}
Finally, using \eqref{maass-usual-comp} and \eqref{shifted-series} above gives $c(N)$ in the Theorem \ref{main-shifted-thm} using \eqref{hol-part-proj}. 

\section{Proof of Theorem \ref{wt-1-main-thm}}\label{wt1-thm-sect}
The proof follows along the lines of the proof of Theorem \ref{main-shifted-thm}. For $g\in S_1(r,\chi_r)$, there exists $M_g\in H_{1}(r,\bar{\chi}_r)$ (see \cite[Proposition 2.1]{Duke-Li}) such that $\xi_1M_g=g$. Moreover, the Fourier expansion of $M_g$ is given by \eqref{pre-xi-g} (see \cite[Eq. 1.3]{Duke-Li} \footnote{$\beta_1(n,y)$ in the notation of \cite{Duke-Li} is precisely $\Gamma(0,4\pi n y)$.}). Write $f(\tau)=\sum_{m= 1}^{\infty}a(m)q^m$ and $g(\tau)=\sum_{m= 1}^{\infty}b(m)q^m$. Therefore, we can write 
\begin{align}\label{wt-1-fmg}
 fM_g(\tau)=   fM_g^+-\sumn_{N\in \Z}\sumn_{m=1}^{\infty}{a(m+N)\bar{b}(m)}\Gamma(0,4\pi my)q^{N}.
\end{align}
Using the shifted convolution estimate $\sum_{m\leq X}a(m+N)\bar{b}(m)\ll_NX^{1-\delta}$ from \cite{har03} and Abel's summation, we obtain near zero
\begin{align}\label{uniform-zero-bound}
\sum_{m\leq \ell}a(m+N)\bar{b}(m)\Gamma(0,4\pi my)\ll_Ny^{-1+\delta}    
\end{align}
uniformly in $\ell$. This ensures that the projection integral is holomorphic at $s=0$ and we can omit $s$-limit in the integral. Moreover, \eqref{uniform-zero-bound} also ensures the interchange of projection integral with the infinite summation in the second term of \eqref{wt-1-fmg}. Now, the theorem follows by computing $\int_{0}^{\infty}\Gamma(0,4\pi m y)e^{-4\pi N y}dy=\log(1+\frac{N}{m})$ from \cite[6.14.1]{NIST:DLMF}.

\section{Proof of Corollary \ref{d-li-corollary}}\label{d-li-co-pf-sec}
Let the assumptions be as in the corollary. Moreover, let $M_{\theta_\phi}(\tau)\in H_1(p,\chi_p)$ denote the distinguished $\xi_1$-preimage of $\theta_\phi$ constructed by Duke and Li in \cite[Theorem 1.1]{Duke-Li}, and write its holomorphic part as $M_{\theta_\phi}^+(\tau)=\sum_{n\gg-\infty}r_{\phi}^+(n)q^n$. It follows from \cite[Lemma 2.3]{Duke-Li} that 
\begin{align}
M_{\theta_\phi}|_1W_p=iM_{\theta_\phi}|_1U_p,\quad \theta_\psi|_1W_p=-i\theta_{\psi}|_1U_p=-i  \theta_\psi,\label{M-theta-invo}  
\end{align}
where $U_p$ can be defined by its action on the Fourier expansion $\sum_nb(n,y)q^n\mapsto \sum_nb(pn,\frac{y}{p})q^n$. Next, define $\tilde{M}_{\theta_\phi}:=\frac{1}{2}(M_{\theta_\phi}+M_{\theta_\phi}|_1U_p)$. Note that $\tilde{M}_{\theta_\phi}$ is a harmonic Maass form of weight 1 and it follows from the definition of $U_p$ and \cite[Theorem 1.1 (ii)]{Duke-Li} that the Fourier coefficients in the holomorphic part of $\tilde{M}_{\theta_\phi}$ lie in $V$.  It follows from \eqref{M-theta-invo} and the (operator) identity $W_p^2=-{\rm Id}$ that
\begin{align}
\tilde{M}_{\theta_\phi}|_1W_p=i\tilde{M}_{\theta_\phi}.  \label{tildeM-W-p-ac}
\end{align}
Moreover, using $\xi_1M_{\theta_\phi}=\theta_\phi$ and  $\theta_{\psi}|_1U_p=  \theta_\psi$, we have 
\begin{align}
    \xi_1\tilde{M}_{\theta_\phi}=\theta_\phi.  \label{xi-im-tildeM}
\end{align}
Next, we consider the form $G=\theta_\psi \tilde{M}_{\theta_\phi}$. Note that, using \eqref{M-theta-invo} and \eqref{tildeM-W-p-ac}, \begin{align}\label{G-inv-id}
G|_2W_p=G.\end{align} However, if we project $G$ without modification, it may lack the decay at the cusps property required by Theorem \ref{decay-lemma}. Via Theorem~\ref{decay-lemma}, this  would ensure that the projection of $G$ belongs to $S^{+}_{2}(p)$, which vanishes under the hypothesis of the corollary. To deal with this, we first note that the using \cite[Lemma 2.2]{Duke-Li} with $f=\theta_\psi$, $g=\theta_\phi$, $\hat{g}=\tilde{M}_{\theta_\phi}$ and the assumption that $\theta_\psi$ and $\theta_\phi$ are distinct (dihedral) newforms, we have
\begin{align}
0=\langle\theta_\psi,\theta_\phi\rangle =\frac{1}{2}(c_{\infty}^+(0)-ic_{0}^{+}(0)), 
\end{align}
where $c_{\infty}^+(0)$ and $c_{0}^{+}(0)$ are the zeroth Fourier coefficients of holomorphic part of $\tilde{M}_{\theta_\phi}$ at cusps $\infty$ and $0$ respectively. However, using \eqref{tildeM-W-p-ac}, we get $c_{0}^{+}(0)=ic_{\infty}^{+}(0)$ and this gives using the above that $c_{\infty}^+(0)=0$. Combining this with the decomposition $G=\theta_\psi\tilde{M}_{\theta_\phi}=\theta_\psi\tilde{M}_{\theta_\phi}^++\theta_\psi\tilde{M}_{\theta_\phi}^-$ and noting that $\theta_\psi\tilde{M}_{\theta_\phi}^-$ contributes only an exponentially decaying term, we obtain
\begin{align}\label{G-exp}
G=\sumn_{m>0}\alpha_mq^{-m}+O(e^{- \pi y}) \quad \text{with}\quad \alpha_m\in V.
\end{align}
The inclusion $\alpha_m\in V$ follows from the fact that the Fourier coefficients of the holomorphic part of $\tilde{M}_{\theta_\phi}$ lie in $V$. Next, consider $J_p$ be the canonical Hauptmodul for $\langle\Gamma_0(p), W_p\rangle$ having Fourier expansion of the shape $q^{-1}+O(q)$ (see \cite[Section 3]{Choi_2006}). Its derivative is a weight 2 modular form for $\Gamma_0(p)$ that satisfy $-q^{-1}+O(q)$. Using this and \eqref{G-exp}, there exists a polynomial $a(X)$ with coefficients in $V$ such that $\tilde G:=G-\mathbf{D}a(J_p)$ decays exponentially at the cusps. Note that $\mathbf{D}a(J_p)|_2W_p=\mathbf{D}a(J_p)$ as $\bf D$ is equivariant with respect to the slash operator. Using this and \eqref{G-inv-id}, we have $\tilde G|_2W_p=\tilde G$. Invoking Theorem \ref{decay-lemma} to $\tilde G$ and using $W_p$ is invariant with respect to the Petersson inner product results in  $\pi_{\mathrm{hol}}\tilde G\in S^{+}_{2}(p)=\{0\}$. As $\mathbf{D}a(J_p)$ is holomorphic, this gives 
\begin{align}\label{proj-til-G-val}
 \pi_{\mathrm{hol}}\tilde G=\pi_{\mathrm{hol}} G   -\mathbf{D}a(J_p)=0.
\end{align}
Applying Theorem \ref{wt-1-main-thm} together with its proof to $G$ results in 
\begin{align}
  \sumn_{N\geq 1} D_2^{\prime}(\theta_\psi,\theta_\phi,N,0)q^N =\theta_\psi \tilde{M}_{\theta_\phi}^{+}- \pi_{\mathrm{hol}} G .
\end{align}
Plugging \eqref{proj-til-G-val} in the above yields
\begin{align}
 \sumn_{N\geq 1} D_2^{\prime}(\theta_\psi,\theta_\phi,N,0)q^N =\theta_\psi \tilde{M}_{\theta_\phi}^{+}- \mathbf{D}a(J_p) .   
\end{align}
Comparing the coefficients of $q^N$ in the above proves the claim as the Fourier coefficients of $\tilde{M}_{\theta_\phi}^{+}$ and $\mathbf{D}a(J_p)$ lie in $V$ from the above discussion.
\section{Proof of Theorem \ref{main-thm1}}\label{section-pf-2}
\begin{enumerate}

\item Let the assumptions be as in the theorem. It follows from  Corollary \ref{bracket-nearly} that $[f_1,f_2]_{\nu}\in    {M}_{k_1+k_2+2\nu}^{!,\leq p_1+p_2+\nu}$. Using \cite[Theorem 1.2]{Li-Zemel} and \cite[Remark 1.4]{Li-Zemel}, the Shintani lift of  $[f,g]_{\nu}$ satisfies 
\begin{align}
{\mathbf{S}}_{1,k_1+k_2+2\nu}([f,g]_{\nu})(\tau)=\sumn_{\substack{t\geq0\\t\equiv 0,1\pmod{4}}}  \left(\sumn_{j=0}^{\lfloor\frac{p_1+p_2+\nu}{2}\rfloor}\frac{{\rm Tr}_{t}({\bf L}_{z}^{2j}[f_1,f_2]_\nu)}{(16\pi y)^jj!}\right)q^{t}  \in  {M}_{k_1+k_2+\nu+\frac{1}{2}}^{\leq \lfloor\frac{p_1+p_2+\nu}{2}\rfloor}(\Gamma_0(4)).
\end{align}
Next, we use Theorem \ref{hol-proj-bracket-main} with $f_1={\mathbf{S}}_{1,k_1+k_2+2\nu}([f,g]_{\nu}),f_2=1$ and $\nu=0$, along with \cite[Eq. 1.8]{Li-Zemel} to get
\begin{align}
    &\pi_{\mathrm{hol}} ({\mathbf{S}}_{1,k_1+k_2+2\nu}([f,g]_{\nu}))(\tau)\\
    &=-a_0(0)\frac{B_{k_1+k_2+\nu}}{k_1+k_2+\nu}+ \frac{1}{\Gamma(k_1+k_2+\nu-\frac{1}{2})}\sumn_{t\geq1}\left(\sumn_{j=0}^{\lfloor\frac{p_1+p_2+\nu}{2}\rfloor}{\Gamma\left(k_1+k_2+\nu-j-\frac{1}{2}\right)(4\pi t)^{j}}\frac{{\rm Tr}_{t}({\bf L}_{}^{2j}[f_1,f_2]_\nu)}{(16\pi )^jj!}\right)q^t.
\end{align}
This proves the claim by using \eqref{const-mainth1} and multiplying by $\Gamma(k_1+k_2+\nu-\frac{1}{2})$.
\item Let the assumptions be as in the theorem. It follows from  Corollary \ref{bracket-nearly} that $[f_1,f_2]_{\nu}\in    {M}_{k_1+k_2+2\nu}^{!,\leq p_1+p_2+\nu}$. Thus, $[f_1,f_2]_{\nu}$ satisfies the hypotheses of Proposition \ref{Li-Zemel-twisted-thm}. Consequently, 
\begin{align}
{\mathcal{S}}_{\Delta,k_1+k_2+2\nu}&([f_1,f_2]_{\nu})\\
&=\sumn_{j=0}^{\lfloor\frac{p_1+p_2+\nu}{2}\rfloor}\frac{|\Delta|^j}{(16\pi y)^jj!}\left((2j)!a_{2j}(0)L(1-k+2j,\chi_\Delta)+\sumn_{d>0}{\rm Tr}_{\Delta,d}({\bf L}^{2j}[f_1,f_2]_{\nu})q^d \right)    
 \end{align}
 lies in $ {M}_{k_1+k_2+\nu+\frac{1}{2}}^{\leq \lfloor\frac{p_1+p_2+\nu}{2}\rfloor}$, where we write \ 
$ \displaystyle [f_1,f_2]_{\nu}(\tau)=\sumn_{n\gg -\infty}\sumn_{j=0}^{p_1+p_2+\nu}\frac{a_j(n)}{y^j}q^{n}.$ \ 
Next, we use Theorem \ref{hol-proj-bracket-main} with $f_1={\mathcal{S}}_{\Delta,k_1+k_2+2\nu}([f,g]_{\nu}),f_2=1$ and $\nu=0$ to get
\begin{align}
 &\pi_{\mathrm{hol}} ({\mathcal{S}}_{\Delta,k_1+k_2+2\nu}([f,g]_{\nu})(\tau)=a_{0}(0)L(1-k,\chi_\Delta)\\
 &+\frac{1}{(k_1+k_2+\nu-\frac{3}{2})!}\sumn_{t\geq1}\left(\sumn_{j=0}^{\lfloor\frac{p_1+p_2+\nu}{2}\rfloor}{\Gamma\left(k_1+k_2+\nu-j-\frac{1}{2}\right)(4\pi t)^{j}}\frac{|\Delta|^j{\rm Tr}_{\Delta,t}({\bf L}_{}^{2j}[f_1,f_2]_\nu)}{(16\pi )^jj!}\right)q^t.
\end{align}
This proves the claim.
\end{enumerate}

{\small \subsection*{Acknowledgements} 
The  author thanks IISc. Bangalore, DST (India) and UGC centre for advanced studies for financial support. 
S.D. is supported by an ANRF grant ANRF/ARGM/2025/000535/MTR from the Ministry of Science and Technology, India. 
This research is supported by the DST FIST program-2021 [TPN-700661]. V.K. would like to thank IISc. for the generous support provided through Institute Postdoctorate fellowship. }
{\small \subsection*{AI Disclosure}
We hereby declare that AI has not been used to prepare this manuscript in {\it any} way except for help (ChatGPT) with the proof of the non-vanishing of $c(1)$ in the Example~\ref{example-s32}.
}
\printbibliography  

\appendix

\section{Computations for Example~\ref{example-s32}} \label{appendix1}

{\footnotesize
First, we show that the coefficient $c(1)$ that essentially contains $D_{K}(f,g,1;k_2-1)$ in the Example \ref{example-s32} is non-zero. 
\begin{lem}
In Example~\ref{example-s32}, the coefficient
\begin{align}
c(1)=  U_0(1)- \frac{4!}{(4\pi)^{5}}D_2(R_4h^2,g;5)\neq 0. 
\end{align}

\end{lem}
\begin{proof}
Using \eqref{hol-proj-in-prod}, we have \ $\displaystyle \langle \pi_{\mathrm{hol}}^{\rm reg} R_{4}h^2M_g,h\rangle^{reg}=\langle R_{4}h^2M_g,h\rangle$.   
Since $\displaystyle \pi_{\mathrm{hol}}^{\rm reg} R_{4}h^2M_g=c(1)h$. Using the above, we get $ \displaystyle c_1\langle h,h\rangle =\langle R_{4}h^2M_g,h\rangle .$
As $\langle h,h\rangle\neq 0,$ it is enough to show that $\langle R_{4}h^2M_g,h\rangle>0$. We do this by unfolding $M_g$. Note that the pre-image under $\xi_{-4}$ of $g$ is given by 
\begin{align}
M_g(\tau)=\sumn_{\gamma\in \Gamma_\infty\setminus\Gamma_0(32)}q^{-1}\left(1-\frac{\Gamma(5,4\pi y)}{24}\right)\mid_{-4}\gamma
\end{align}
such that $\xi_{-4}(M_g)=\frac{(4\pi)^{24}}{24}g$ (see \cite[Theorem 6.11]{BringmannFolsomOnoRolen2017}). Let us denote by $c_{h^2}(n)$ the $n$-th Fourier coefficient of $h^2$. Therefore, we obtain that \ $R_4h^2=\sumn_{r\geq2}c_{h^2}(r)\left(r-\frac{4}{4\pi y}\right)q^r$. Unfolding, along with the Fourier expansion of $R_4h^2$ results in 
\begin{align}
\langle R_{4}h^2M_g,h\rangle{=}\frac{1}{4\pi}\sumn_{n=1}^{\infty}c_{h^2}(n+1)c_{32}(n)\int\nolimits_{0}^{\infty}e^{-nu}\left(n+1-\frac{4}{u}\right)\left(1-\frac{\Gamma(5,u)}{24}\right)du.\label{unf-Mg-step}
\end{align}
Using  $\int\nolimits_{0}^{\infty}e^{-nu}\left(1-\frac{\Gamma(5,u)}{24}\right)du=\frac{1}{n(n+1)^5},\quad
\int\nolimits_{0}^{\infty}e^{-nu}\left(1-\frac{\Gamma(5,u)}{24}\right)\frac{du}{u}=\sumn_{r=5}^\infty \frac{1}{(n+1)^rr}$
into \eqref{unf-Mg-step} along with $\frac{1}{n(n+1)^4}=\frac{1}{(n+1)^5\left(1-\frac{1}{n+1}\right)}=\sumn_{r=5}^{\infty}\frac{1}{(n+1)^r}$ results in 
\begin{align}
\langle R_{4}h^2M_g,h\rangle=\frac{1}{4\pi}\sumn_{n=1}^{\infty}c_{h^2}(n+1)b(n)\sumn_{r=5}^{\infty}\left(1-\frac{4}{r}\right)\frac{1}{(n+1)^r}. \label{unf-Mg-step-1}
\end{align}
Denote by $\alpha_n=\sumn_{r=5}^{\infty}\left(1-\frac{4}{r}\right)\frac{1}{(n+1)^r}$, then 
\begin{align}\label{alpha-n-bd}
   &\alpha_n\leq \frac{1}{5n^2(n+1)^3},\quad\alpha_1>\frac{11}{960}.
\end{align}
Using ${\rm SL}_{2}(\Z)$ invariance of $y^{\frac{1}{4}}|\eta(\tau)|$, we can assume $\tau$ in the standard fundamental domain $F$ with ${\rm Im}(\tau)\geq \sqrt{3/2}$. Using this and the definition of $\eta$, we have $y^{\frac{1}{4}}|\eta(\tau)|\leq \frac{4}{5}$. Using this to $\eta(4\tau)$ and $\eta(8\tau)$ gives $y|h(\tau)|\leq \frac{(4/5)^4}{\sqrt{32}}<\frac{3}{40}$.
Using this and the Fourier coefficient formula applied to $a_h(n)$ and $a_{h^2}(n)$ leads to $c_{32}(n)<  e^{2\pi n y}\frac{3}{40y}$ and $ c_{h^2}(n)< e^{2\pi n y}\left(\frac{3}{40y}\right)^2$. Substituting $y=1/2\pi n$ and $y=1/\pi n$ into $ c_{h}(n)$ and $c_{h^2}(n)$ respectively result in 
\begin{align}\label{c-h-n-bd}
|c_{32}(n)|  <\frac{27}{20}n,\quad |c_{h^2}(n)|<\left(\frac{27}{40}\right)^2n^2,  
\end{align}
where we use $\pi e<9$. Using \eqref{alpha-n-bd} and \eqref{c-h-n-bd} gives 
\begin{align}\label{ser-bd-pref}
 |c_{h^2}(n+1)c_{32}(n)\alpha_n|<\frac{1}{8n(n+1)}.  
\end{align}
Note that using using the definition of $h$, $a_{32}(n)=0$ unless $n\equiv 1\pod{4}$. Using this along with $c_{32}(1)=1=c_{h^2}(2)$ into \eqref{unf-Mg-step-1} results in 
\begin{align}\label{pre1-c}
4\pi   \langle R_{4}h^2M_g,h\rangle= \alpha_1+\sumn_{t\geq 1}c_{h^2}(4t+2)c_{32}(4t+1)\alpha_{4t+1}.
\end{align}
Finally, using \eqref{ser-bd-pref} results in 
\begin{align}\label{pre2-c}
 \left| \sumn_{t\geq 1}c_{h^2}(4t+2)c_{32}(4t+1)\alpha_{4t+1} \right|<\frac{1}{8}\sumn_{t\geq 1}\frac{1}{(4t+1)^2}  \leq \frac{9}{800}.
\end{align}
Using \eqref{alpha-n-bd} and \eqref{pre2-c} into \eqref{pre1-c} proves the claim.
\end{proof}
Next, we establish the asymptotic growth in discriminant $t$ of traces of $j_m'(E_2^{*})^{2n}$ as stated in \eqref{asymp-main-thm}.
\subsection{Proof of \eqref{asymp-main-thm}}

First we need to compute the image of $j_{m}'E_{2}*$ under the lowering operator.
\begin{lem}\label{L-images-jE}
 For integers $r\geq n\geq 0$ and any holomorphic function $f:\H\to \C$, we have 
 \begin{align}
     {\bf L}^{r}(f(E_{2}^*)^n)=\frac{n!}{(n-r)!}\left(\frac{3}{\pi}\right)^r(E_{2}^{*})^{p-r}f.
 \end{align}
 \begin{proof}
This follows directly using ${\bf L}E_{2}^*=\frac{3}{\pi}$ and the fact that $\bf L$ kills holomorphic functions. More precisely, we have
$
{\bf L}^r(f(E_{2}^*)^n)={\bf L}^r((E_{2}^*)^n)f=\frac{n!}{(n-r)!}\left(\frac{3}{\pi}\right)^r(E_{2}^{*})^{p-r}f.
$
 \end{proof}
\end{lem}
For a fundamental discriminant $t<0$, using \eqref{n-th-coeff-cohen} and  comparing the $|t|$-th
Fourier coefficient from \eqref{def:cusps-sub} results in 
\begin{align}\label{coeff-comp-asymp}
\frac{1}{\Gamma(\frac{1}{2}+2n)}  \mathcal{T}_{\Delta,|t|}(j_{m}'(E_{2}^*)^{2n})-  a_{0,2n}^{m}L(-2n,\chi_{\Delta})\frac{L(-2n,\chi_{t})}{\zeta(-4n-1)}=c_{n}(t),
\end{align}
where $c_{n}(t)$ denotes the $|t|$-th
Fourier coefficient of $\mathfrak{C}_{n}(\tau)$. 
Next, using \eqref{main-traces-comb} in \eqref{coeff-comp-asymp} results in
\begin{align}\label{bef-lin-eq-asymp}
\frac{1}{\Gamma(\frac{1}{2}+2n)}  \sumn_{j=0}^{n}\frac{t^j\Gamma(\frac 12+2n-j)}{4^jj!}{\rm Tr}_{\Delta,|t|}({\bf L}^{2j}j_m'(E_{2}^*)^{2n})-  a_{0,2n}^{m}L(-2n,\chi_{\Delta})\frac{L(-2n,\chi_{t})}{\zeta(-4n-1)}=c_{n}(t).
\end{align}
By applying Lemma \ref{L-images-jE} and using \eqref{const-jE}, the left-hand side of the expression above becomes
\begin{align}
\frac{1}{\Gamma(\frac{1}{2}+2n)}  \sumn_{j=0}^{n-1}\frac{|t|^j\Gamma(\frac 12+2n-j)}{4^jj!}\frac{(2n)!}{(2n-2j)!}\left(\frac{3}{\pi}\right)^{2j}{\rm Tr}_{\Delta,|t|}(j_m'(E_{2}^*)^{2n-2j})-\mathcal{A}_{n,m}  L(-2n,\chi_{t}),   
\end{align}
where we use the fact that ${\rm Tr}_{\Delta,|t|}(j_m')=0$. Change in variables $j\mapsto n-\ell$ results in 
\begin{align}
 \sumn_{\ell=1}^{n}\frac{|t|^{n-\ell}\Gamma(n+\ell+\frac 12)(2n)!}{(n-\ell)!\Gamma(\frac{1}{2}+2n)(2\ell)!}   \left(\frac{3}{\pi}\right)^{2(n-\ell)}{\rm Tr}_{\Delta,|t|}(j_m'(E_{2}^*)^{2\ell})-  \mathcal{A}_{n,m}  L(-2n,\chi_{t}).
\end{align}
Denote $\beta=9/4\pi^2$. Labeling $X_{n,\ell}(t):=\frac{(\beta |t|)^{n-\ell}\Gamma(n+\ell+\frac 12)(2n)!}{(n-\ell)!\Gamma(\frac{1}{2}+2n)(2\ell)!} $, we can write using the above and \eqref{bef-lin-eq-asymp} 
\begin{align}\label{lin-sys-asymp}
\sumn_{\ell=1}^{n}X_{n,\ell}(t){\rm Tr}_{\Delta,|t|}(j_m'(E_{2}^*)^{2\ell})=\mathcal{A}_{n,m}  L(-2n,\chi_{t})+c_{n}(t).    
\end{align}
If we define $Y_{n,\ell}(t):=\frac{(-\beta|t|)^{n-\ell}\Gamma(2\ell+\frac 32)(2n)!}{(n-\ell)!\Gamma(n+\ell+\frac 32)(2\ell)!}$ for $1\leq \ell\leq n$ and $Y_{n,\ell}(t):=0$ for $\ell>n$, then we claim that 
\begin{align}\label{inv-lin-sys-asymp}
{\rm Tr}_{\Delta,|t|}(j_m'(E_{2}^*)^{2n}) =\sumn_{\ell=1}^{n}Y_{n,\ell}(t)(\mathcal{A}_{\ell,m}  L(-2\ell,\chi_{t})+c_{\ell}(t)).   
\end{align}
To see this, it suffices to show that $XY={\rm id}$, where $X$, $Y$ are $n\times n$ matrices with their $(n,m)$-th entry given by $X_{n,m}$ and $Y_{n,m}$ respectively. As $XY$ is a lower triangular matrix, it suffices to compute $(XY)_{n,\ell}$ for $n\geq \ell$. We have 
\begin{align}
&(XY)_{n,\ell}=\sumn_{k=\ell}^{n}X_{n,k}Y_{k,\ell}= \sumn_{k=\ell}^{n} \frac{(\beta |t|)^{n-k}\Gamma(n+k+\frac 12)(2n)!}{(n-k)!\Gamma(\frac{1}{2}+2n)(2k)!} \frac{(-\beta|t|)^{k-\ell}\Gamma(2\ell+\frac 32)(2k)!}{(k-\ell)!\Gamma(k+\ell+\frac 32)(2\ell)!}\nonumber\\
&=\frac{(2n)!\Gamma(2\ell+\frac 32)}{(2\ell)!\Gamma(2n+\frac 12)}(\beta|t|)^{k-\ell}\sumn_{k=\ell}^{n}\frac{(-1)^{k-\ell}\Gamma(n+k+\frac{1}{2})}{(n-k)!(k-\ell)!\Gamma(k+\ell+\frac 32)}.\label{prod-matr-asyp}
\end{align}
It is evident from the above equation that $(XY)_{n,n}=1$. Now suppose $r=n-\ell\geq1$ and $s=k-\ell$. With this substitution, $\frac{1}{(n-k)!(k-\ell)!}=\frac{1}{(r-s)!s!}=\frac{1}{r!}\binom{r}{s}$ the sum in \eqref{prod-matr-asyp} can be rewritten as 
\begin{align}\label{prod-exp-asymp}
 \sumn_{s=0}^{r}  \frac{(-1)^s}{r!} \binom{r}{s}\frac{\Gamma(s+2\ell+r+\frac 12)}{\Gamma(s+2\ell+\frac{3}{2})}=\frac{1}{r!} \sumn_{s=0}^{r} (-1)^s  \binom{r}{s}\prod_{b=0}^{r-2}(b+s+2\ell+\frac{3}{2}).
\end{align}
For $r=1$, the product is empty and equals one. Otherwise, it is a polynomial of degree $r-1$. Therefore, in any case, the product is a polynomial (in $s$), say $\mathcal{P}(s)$, of degree $r-1$. It follows that using \eqref{prod-exp-asymp}
\begin{align}
\sumn_{s=0}^{r}  \frac{(-1)^s}{r!} \binom{r}{s}\frac{\Gamma(s+2\ell+r+\frac 12)}{\Gamma(s+2\ell+\frac{3}{2})}=  \frac{1}{r!} \sumn_{s=0}^{r}(-1)^s   \binom{r}{s} \mathcal{P}(s)=0.
\end{align}
Using the above into \eqref{prod-matr-asyp} results in $(XY)_{m,\ell}=0$ for $n>\ell$. This establishes \eqref{inv-lin-sys-asymp}. Then using \eqref{const-jE}, we write \eqref{inv-lin-sys-asymp} as 
\begin{align}
{\rm Tr}_{\Delta,|t|}(j_m'(E_{2}^*)^{2n}) =\sumn_{\ell=1}^{n}\mathcal{G}_{n,\ell}t^{n-\ell}\mathcal{A}_{\ell,m}  L(-2\ell,\chi_{t})+\sumn_{\ell=1}^{n}\mathcal{G}_{n,\ell}t^{n-\ell}c_{\ell}(t)   . 
\end{align}
Using the functional equation $L(-2\ell,\chi_{t})=\frac{(-1)^\ell(2\ell)!}{4^\ell \pi^{2\ell+1}}|t|^{2\ell+\frac 12}L(2\ell+1,\chi_t)$ (see \cite[Theorem 4.15]{IwaniecKowalski2004}), we can write the above as 
\begin{align}
{\rm Tr}_{\Delta,|t|}(j_m'(E_{2}^*)^{2n}) =(-1)^{n}\sumn_{\ell=1}^{n}\mathcal{G}_{n,\ell}\frac{(2\ell)!}{4^\ell \pi^{2\ell+1}}\mathcal{A}_{\ell,m} |t|^{n+\ell+\frac 12} L(2\ell+1,\chi_{t})+\sumn_{\ell=1}^{n}\mathcal{G}_{n,\ell}t^{n-\ell}c_{\ell}(t). \label{raw-bef-asymp}
\end{align}
Next, we estimate the second term in \eqref{raw-bef-asymp} by applying the Kohnen–Zagier formula together with the Weyl-type subconvexity bound of Petrow and Young \cite{PetrowYoung2019} for quadratic twists of modular \(L\)-functions.
\begin{lem}\label{arb-est-lem}
For each $\epsilon >0$, $c_\ell(t)\ll_{\mathfrak{C}_{\ell},\epsilon}|t|^{\ell+\frac{ 5}{12}+\epsilon}$    .
\end{lem}
\begin{proof}
Write each $\mathfrak{C}_{\ell}$ as a linear combination of a basis of Hecke eigenforms.  Hence, there exist constants $a_j\in \mathbb{C}$ (depending on $\mathfrak{C}_{\ell}$) such that \ 
$\displaystyle c_{\ell}(t)=\sumn_{j=1}^{r}a_jc_{\ell,j}(t)$, \    
where $r=\dim \mathbb{S}_{2\ell+1+\frac{1}{2}}^+$ and $c_{\ell,j}(t)$ are the $|t|$-th Fourier coefficients of eiegnforms $\mathfrak{C}_{\ell,j}$. Let $G_{\ell,j}$ be the corresponding level-one integral-weight normalized
eigenform. It follows from the Kohnen-Zagier formula \cite[Theorem 1]{Kohnen1981} and \cite[Corollary 1]{PetrowYoung2019}\footnote{Note that in the notation of our paper $L(G,\chi_t,k)=L(\frac{1}{2},f\otimes\chi_t)$.} of Petrow-Young that 
\begin{align}
 |c_{\ell,j}(t)|^2=\frac{\Gamma(2\ell+1)}{\pi^{2\ell+1}}\frac{\langle \mathfrak{C}_{\ell,j},\mathfrak{C}_{\ell,j}\rangle}{\langle G_{\ell,j},G_{\ell,j} \rangle}|t|^{2\ell+\frac{1}{2}}L(G,\chi_t,k)\ll_{\mathfrak{C}_{\ell,j},\epsilon}|t|^{2\ell+\frac{1}{2}+\frac{1}{3}+\epsilon}.   
\end{align}
It follows that
\begin{align}
  |c_{\ell}(t)|=\sumn_{j=1}^{r}|a_j||c_{\ell,j}(t)|\leq   \left(\sumn_{j=1}^r|a_j|K_{j,\epsilon}\right)|t|^{\ell+\frac{5}{12}+\epsilon},
\end{align}
where $K_{\nu,j}$ is the  admissible constant depending on the $j$-th eigenform. 
This proves the claim.
\end{proof}
Finally, using Lemma \ref{arb-est-lem} to estimate each $c_\ell(t)$ in the second term of \eqref{raw-bef-asymp} proves the claim.
}
\section{Proof of Proposition \ref{Li-Zemel-twisted-thm}} \label{appendix2}

{\footnotesize
\subsection{Proof of Proposition \ref{Li-Zemel-twisted-thm}}
We adopt the notation and terminologies of \cite{Li-Zemel}. We apply \cite[Corollary 4.4]{Li-Zemel} to the lattice $L_\Delta := \Delta L$, where $L$ denotes the lattice defined in \cite[Eq. 2.8]{Li-Zemel}. It follows that 
\begin{align}
  \mathcal{I}_{k,L_{\Delta}}(\tau,f)=\sumn_{h\in D_{L_{\Delta}}}  \mathcal{I}_{k,L_{\Delta},h}^{\rm nh}(\tau,f)\mathfrak{e}_h\in  {M}_{k+\frac{1}{2}}^{\leq \lfloor\frac{p}{2}\rfloor}({\rm Mp}_{2}(\Z),\rho_{L_{\Delta}}).
\end{align}
Next, using \cite[Corollary 3.3]{AE2013} along with \cite[Example 3]{BDE} in the above gives $\mathcal{I}_{k,L_{\Delta}}(\tau,f)=\sumn_{\delta\in D_{L_{\Delta}}}\chi_{\Delta}(\delta)   \mathcal{I}_{k,L_{\Delta},\delta}^{\rm nh}(4\tau,f)\in \mathbb{M}_{k+\frac{1}{2}}^+(4).$ Plugging the definition of $\mathcal{I}_{k,L_{\Delta},\delta}^{\rm nh}(4\tau,f)$ from \cite[Eq. 4.12]{Li-Zemel} and splitting the sum into $d>0$ and $d=0$ by substituting $4m=d$ results in
\begin{align}
&\mathcal{I}_{k,L_{\Delta}}(\tau,f)= \sumn_{j=0}^{\lfloor\frac{p}{2}\rfloor}\sumn_{\delta\in D_{L_{\Delta}}}\chi_{\Delta}(\delta)\sumn_{0\leq m\in \Z+Q_{\Delta}(\delta)}   \frac{{\rm Tr}_{m,\delta}(\mathbf{L}^{2j}f)}{(16\pi v)^{j}j!}q^{4m}\\
&=\sumn_{j=0}^{\lfloor\frac{p}{2}\rfloor}\frac{1}{(16\pi v)^{j}j!}\left(\sumn_{\delta\in D_{L_{\Delta}}}\chi_{\Delta}(\delta){\rm Tr}_{0,\delta}(\mathbf{L}^{2j}f)+\sumn_{\delta\in D_{L_{\Delta}}}\chi_{\Delta}(\delta)\sumn_{0< \frac{d}{4}\in \Z+{\bf Q}_{\Delta}(\delta)}   {{\rm Tr}_{d/4,\delta}(\mathbf{L}^{2j}f)}q^{d}\right),
\end{align}
where ${\bf Q}_{\Delta}(X):=-\frac{{\rm det }X}{|\Delta|}$ and ${\rm Tr}_{m,\delta}(\mathbf{L}^{2b}f)$ is defined in \cite[Eq. 4.7, 4.8]{Li-Zemel}. By the definition of ${\rm Tr}_{m,\delta}(.)$ in \cite[Eq. 4.7]{Li-Zemel}, it vanishes when $\frac{d}{4}\notin \Z+{\bf Q}_{\Delta}(\delta)$, and we can interchange the latter sum over $\delta$ with $\frac{d}{4}$ to obtain  
\begin{align}
&\mathcal{I}_{k,L_{\Delta}}(\tau,f)=\sumn_{j=0}^{\lfloor\frac{p}{2}\rfloor}\frac{1}{(16\pi v)^{j}j!}\left(\sumn_{\delta\in D_{L_{\Delta}}}\chi_{\Delta}(\delta){\rm Tr}_{0,\delta}(\mathbf{L}^{2j}f)+\sumn_{0< \frac{d}{4}\in \Z+{\bf Q}_{\Delta}(\delta)} \sumn_{\delta\in D_{L_{\Delta}}}\chi_{\Delta}(\delta)  {{\rm Tr}_{d/4,\delta}(\mathbf{L}^{2j}f)}q^{d}\right).\label{shin-bef-norm}
\end{align}
Set $E:=|\Delta|.$ Using \eqref{shin-bef-norm}, define 
\begin{align}
{\mathcal{S}}_{\Delta,k}(f):=\frac{E^{\frac{k-1}{2}}}{I}   \mathcal{I}_{k,L_{\Delta}}(\tau,f).
\end{align}
Let $H:=\bar{\Gamma}_{L_{\Delta}}\subset \bar{\Gamma}=\mathrm{PSL}_2(\mathbb{Z}) $ is the discriminant kernel of $L_{\Delta}$ (see \cite[Section 2.2]{Li-Zemel}) and $I=[\bar{\Gamma}:H]$. Using the definition of ${\rm Tr}_{0,\delta}(g)$ from \cite[Eq. 4.8]{Li-Zemel} with $\epsilon_\ell=1, \beta_\ell=E, N=1/E$ and $\omega_{\ell,\delta}=\frac{a}{c}\pmod{\Z}$, a computation gives
\begin{align}
&\frac{E^{\frac{k-1}{2}}}{I}    \sumn_{\delta\in D_{L_{\Delta}}}\chi_{\Delta}(\delta){\rm Tr}_{0,\delta}(\mathbf{L}^{2j}f)= {E^{k-1-j}}c_{\mathbf{L}^{2j}f} (0,0)\sumn_{c\pmod{E}}\chi_{\Delta}(c)\Phi_{k-j}\Big(\frac{c}{E}\Big).  
\end{align}
Next, using \cite[Eq. 3.40]{Li-Zemel}, we write $\Phi_{k-j}\Big(\frac{c}{E}\Big)=-\frac{B_{k-j}(\frac{c}{E})}{k-j}$ with $B_{k-j}(x)$ be the Bernoulli polynomial. Using this in the above equation with \cite[(25.15.3), (25.11.14)]{NIST:DLMF} and $c_{\mathbf{L}^{2j}f} (0,0)=(2j)!a_{2j}(0)$ gives
\begin{align}\label{zeroth-trace}
&\frac{E^{\frac{k-1}{2}}}{I}    \sumn_{\delta\in D_{L_{\Delta}}}\chi_{\Delta}(\delta){\rm Tr}_{0,\delta}(\mathbf{L}^{2j}f)= E^j(2j)!a_{2j}(0)L(1-k+2j,\chi_\Delta).
\end{align}
Next, combining the definitions of the cycle integrals in the non-split and split  hyperbolic cases in \cite[(4.2), (4.6)]{Li-Zemel} 
with \cite[Proposition 4.1]{Li-Zemel}, and using the computations 
from \cite[Sections 2.2 and 2.3]{Li-Zemel}, we see that the trace
$\sumn_{\delta\in D_{L_{\Delta}}}\chi_{\Delta}(\delta)
{\rm Tr}_{d/4,\delta}(\mathbf{L}^{2j}f)q^{d}$
agrees, up to normalization, with the traces defined in \eqref{def:twisted-trace-gen} and \eqref{square-trace-non-twist} in the non-square and square  discriminant cases, respectively. More precisely, we have 
\begin{align} \label{non-zeroth-trace}
\frac{E^{\frac{k-1}{2}}}{I}\sum\limits_{\delta\in D_{L_{\Delta}}}\chi_{\Delta}(\delta)  {{\rm Tr}_{d/4,\delta}(\mathbf{L}^{2j}f)}=F^j{\rm Tr}_{\Delta,d}({\bf L}^{2j}f).
\end{align}
Finally, plugging \eqref{zeroth-trace} and \eqref{non-zeroth-trace} into \eqref{shin-bef-norm} proves the claim.

\end{document}